\documentclass[11pt]{amsart}

\usepackage[margin=1in]{geometry} 
\usepackage[utf8]{inputenc}
\usepackage[T1]{fontenc}
\usepackage{changepage}
\usepackage{amsmath,amsthm,amssymb}
\usepackage{hyperref}
\hypersetup{
    colorlinks=true,
    linkcolor=blue,
    citecolor=blue,   
    filecolor=blue,
    urlcolor=blue
}
\usepackage{cleveref}
\usepackage{stmaryrd}
\usepackage[shortlabels]{enumitem}
\usepackage{mathrsfs}
\usepackage[most]{tcolorbox}
\usepackage[backend=biber, sortcites=true, style=alphabetic,useprefix=true]{biblatex}

\newcommand{\af}{\mathfrak a}
\newcommand{\bfr}{\mathfrak b}

\newcommand{\pf}{\mathfrak p}

\newcommand{\mf}{\mathfrak m}

\newcommand{\nf}{\mathfrak n}

\newcommand{\ab}{\mathbf{a}}
\newcommand{\bb}{\mathbf{b}}

\newcommand{\xb}{\mathbf{x}}
\newcommand{\yb}{\mathbf{y}}

\newcommand{\C}{\mathbb C}

\newcommand{\Q}{\mathbb Q}
\newcommand{\R}{\mathbb R}
\newcommand{\Z}{\mathbb Z}

\newcommand{\Ac}{\mathcal A}

\newcommand{\Ec}{\mathcal E}

\newcommand{\Jc}{\mathcal J}

\newcommand{\Oc}{\mathcal O}

\DeclareMathOperator{\lct}{lct}
\DeclareMathOperator{\Spec}{Spec}
\DeclareMathOperator{\ini}{in}
\DeclareMathOperator{\vol}{vol}
\DeclareMathOperator{\val}{val}
\DeclareMathOperator{\gr}{gr}

\DeclareMathOperator{\codim}{ht}
\DeclareMathOperator{\ord}{ord}

\newcommand{\ceil}[1]{\lceil #1\rceil}
\newcommand{\lr}[1]{\langle #1 \rangle}
\newcommand{\floor}[1]{\left\lfloor#1\right\rfloor}

\renewcommand{\bar}{\overline}

\DeclareMathOperator{\Val}{Val}

\newcommand{\rProj}{\underline{\mathrm{Proj}}}

\theoremstyle{plain}
\newtheorem{theorem}{Theorem}[section]
\newtheorem{lemma}[theorem]{Lemma}
\newcommand{\thistheoremname}{}
\newtheorem{genericthm}[theorem]{\thistheoremname}

\newtheorem*{genericthm*}{\thistheoremname}
\newenvironment{namedthm*}[1]
  {\renewcommand{\thistheoremname}{#1}%
   \begin{genericthm*}}
  {\end{genericthm*}}

\theoremstyle{definition}
\newtheorem{remark}[theorem]{Remark}
\newtheorem{example}[theorem]{Example}
\newtheorem{prop}[theorem]{Proposition}
\newtheorem{defn}[theorem]{Definition}
\newtheorem{corollary}[theorem]{Corollary}
\newtheorem{claim}[theorem]{Claim}
\newtheorem{notation}[theorem]{Notation}
\crefname{prop}{Proposition}{Propositions}
\Crefname{prop}{Proposition}{Propositions}
\Crefname{lemma}{Lemma}{Lemmas}
\Crefname{notation}{Notation}{Notations}
\crefname{notation}{notation}{notations}
\crefname{defn}{Definition}{Definitions}
\Crefname{defn}{Definition}{Definitions}
\Crefname{conj}{Conjecture}{Conjectures}

\begin{document}

\title[A numerical characterization of monomial valuations]{A numerical characterization of monomial valuations via Demailly--Pham's inequality}

\begin{abstract}
Let $X$ be a smooth complex variety and $v: K(X)^\times\to \R$ a valuation with center $\xi\in X$ and finite log discrepancy $A_X(v)$. Demailly and Pham (2014) gave a lower bound on $A_X(v)$ in terms of the mixed multiplicities of $v$ and $\mathrm{ord}_\xi$. We show that this lower bound is attained precisely when $v$ is a \textit{monomial} valuation in some local coordinates around $\xi$. As a consequence, we confirm a conjecture of Bivi\`a-Ausina. 
\end{abstract} 
\author[Baily]{Benjamin Baily}
\address{Department of Mathematics, University of Michigan, Ann Arbor, MI 48109 USA}
\email{bbaily@umich.edu}
\thanks{The author was supported by a Simons Dissertation Fellowship. This work was conducted while the author was visiting the University of Illinois Chicago}
\maketitle
\section{Introduction}
Let $X$ be a smooth complex variety, $Z\subseteq X$ a closed subscheme, and $\xi\in Z$ a point. The {log canonical threshold} of the pair $(X, Z)$ at $\xi$, denoted $\lct_\xi(X, Z)$, is a positive rational number which measures the singularities of the embedding $Z\subseteq X$ near the point $\xi$. A smaller value of the lct corresponds to a worse singularity, less tractable from the perspective of the minimal model program. Naturally, then, a classical problem in complex algebraic geometry is to bound the lct from below using other invariants of $Z$ and $X$. An early result in this direction is by Skoda \cite{skoda_psh_1972}: if $I_Z$ is the defining ideal sheaf of $Z$, then $\lct_\xi(X,Z)$ is bounded below by $1/\ord_{\xi}(I_Z)$.

Let $(R, \mf)$ denote the local ring of $X$ at $\xi$. If $I:= I_ZR$ is $\mf$-primary (i.e. when $\xi$ is a generic point of an irreducible component of $Z$), de Fernex, Ein, and Musta\c{t}\u{a} proved a new bound using the Hilbert-Samuel multiplicity $e(I)$. With $n = \dim R$, we have 
\[
\frac{n}{e(I)^{1/n}}\leq \lct(I),
\]
which neither implies nor is implied by Skoda's bound; the two bounds, however, admit a common refinement due to Demailly and Pham.

For $1\leq j\leq n$, let $e_{j}(I)$ denote the mixed Hilbert-Samuel multiplicity $e(I, \dots, I, \mf, \dots, \mf)$ with $j$ copies of $I$ and $n-j$ copies of $\mf$. The main result of \cite{demailly_sharp_2014} in the algebraic case\footnote{Using Demailly approximation, the authors prove a more general lower bound on the log canonical threshold of a \textit{plurisubharmonic function} $\varphi:\C^n\to \R\cup \{-\infty\}$.} says
\[
\mathcal{E}_n(I):= \frac{1}{e_1(I)} + \frac{e_1(I)}{e_{2}(I)} + \dots + \frac{e_{n-1}(I)}{e_{n}(I)} \leq 
\lct(I),
\]
which implies \cite{skoda_psh_1972} by truncation and \cite{de_fernex_multiplicities_2004} by the AM-GM inequality. Demailly and Pham also showed that this bound is sharp: if $x_1,\dots, x_n$ is a system of coordinates for $\mf$, $d_1\leq \dots \leq d_n$ are positive integers, and $I = (x_1^{d_1},\dots, x_n^{d_n})$, then $e_j(I) = d_1\dots d_j$, so $\Ec_n(I) = \frac{1}{d_1}+\dots + \frac{1}{d_n}$. By \cite{howald_multiplier_2001}, this coincides with $\lct(I)$. We prove that, up to integral closure of $I$ and a local change of coordinates, these are the only examples attaining the lower bound. This confirms a conjecture of Bivi\`a-Ausina \cite[Remark 3.7]{bivia-ausina_Lojasiewicz}.
\begin{namedthm*}{Corollary A}[cf. Corollary \ref{cor:MAIN-filtration}]\label{cor:intro-ideals}
    We have $\lct(I) = \Ec_n(I)$ if and only if there exist local coordinates $x_1,\dots, x_n$ for $R$ and positive integers $d_1,\dots, d_n$ such that the integral closures of $I$ and $(x_1^{d_1},\dots, x_n^{d_n})R$ coincide.
\end{namedthm*}
The above result is a consequence of a more general result about valuations (Theorem \hyperref[thm:intro-val]{B}), which we discuss below. Our proof of Theorem \hyperref[thm:intro-val]{B} comes by exhibiting and analyzing a new proof of \cite{demailly_sharp_2014} following a natural inductive approach.

The results \cite{de_fernex_multiplicities_2004,demailly_sharp_2014} are proved using degeneration to monomial ideals, but a natural alternative approach to \cite{demailly_sharp_2014} would be to cut down by one dimension at a time and bound the change in the lct. Pham posed a question \cite{pham_hayama_2019} as to whether one could show that, with $h$ a general element of $\mf$ and $\bar{R}:= R/(h)$, we have
\begin{equation}\label{eq:conj-pham}
\lct(R, I) \underbrace{\geq}_{\substack{\text{conjectured \cite{pham_hayama_2019}}\\\text{ \cite[Question 1.3]{kim_teissier_2021}}}} \lct(\bar{R}, I\bar{R}) + \frac{e_{n-1}(I)}{e_{n}(I)} \geq \Ec_{n-1}(I\bar{R}) + \frac{e_{n-1}(I)}{e_{n}(I)} = \Ec_{n}(I).
\end{equation}
Unfortunately, de Fernex notes (\cite{dF_counter_2026}, see \cite[Example 3.13]{baily2026homogeneousidealsminimalsingularity}) that the conjectured inequality fails in general. 

Our first contribution is a geometric approach that yields the desired inductive proof: replacing $I$ by a sequence of valuation ideals, the first inequality does hold. We pick one of the divisorial valuations $\ord_E$ which computes $\lct(I)$. Define the normalized valuation $v = \ord_E/\ord_E(I)$ so that $v(I) = 1$. Define the filtration of ideals $\af_\bullet(v)$ by setting $\af_\lambda(v) = \{f\in R:v(f)\geq \lambda\}$ for all $\lambda\in \R$. The limits
\begin{align*}
\lct(\af_\bullet(v)) := \lim_{\lambda\to \infty} \lambda\lct(\af_\lambda(v))\\ e_j(\af_\bullet(v)) := \lim_{\lambda\to\infty} \lambda^{-j}e_j(\af_\lambda(v))\\ \Ec_n(\af_\bullet(v)):=\lim_{\lambda\to\infty}\lambda \Ec_n(\af_\lambda(v))
\end{align*}
all exist, and moreover $\lct(\af_\bullet(v))  = \lct(I)$ and $\Ec_n(\af_\bullet(v)) \geq \Ec_n(I)$.

The idea is that \eqref{eq:conj-pham} holds for the graded sequence\footnote{For divisorial valuations, we use the $\ord_E(I)^{-1}\Z$-indexed sequence; for arbitrary valuations we use the full $\R$-indexed sequence.} $\af_\bullet(v)$. Concretely, let $h\in \mf$ be \textit{very} general (see Lemma \ref{lemma:pham}). Let $\bfr_\bullet(v)$ denote the filtration on $\bar{R}:= R/(h)$ given by $\bfr_\lambda(v) = \af_\lambda(v) \cdot \bar{R}$. Lemmas \ref{lemma:pham} and \ref{lemma:loja} imply that 
\[
\lct(R, \af_\bullet(v)) \geq \lct\left(\bar{R}, \bfr_\bullet(v)\right) + \frac{e_{n-1}(\af_\bullet(v))}{e_n(\af_\bullet(v))},
\]
and Demailly--Pham's inequality in dimension $n-1$ implies that
\begin{align}
\Ec_{n}(\af_\bullet(v)) & \leq \lct\left(\bar{R}, \bfr_\bullet(v)\right) + \frac{e_{n-1}(\af_\bullet(v))}{e_{n}(\af_\bullet(v))}\label{eq:top}
\\&\leq \lct(\af_\bullet(v)).\label{eq:bot}
\end{align}
Combining the estimates $\Ec_n(I)\leq \Ec_n(\af_\bullet(v))$ and $\lct(I) = \lct(\af_\bullet(v))$, we deduce Demailly--Pham's inequality in dimension $n$ (see Proposition \ref{prop:DP-reproof}).

We now have the language to state the main theorem that implies Corollary \hyperref[cor:intro-ideals]{A} and sketch its proof. 

\begin{namedthm*}{Theorem B}[cf. Theorem \ref{thm:MAIN}]\label{thm:intro-val}
    Let $X$ be a smooth variety over an uncountable algebraically closed field $k$ of characteristic $0$. Let $\xi\in X$ be a closed point and set $n = \dim \Oc_{X,\xi}$. Let $v$ be a valuation on $K(X)$ with center $\xi$. Then the following are equivalent:
    \begin{enumerate}[(i)]
        \item $\Ec_n(\af_\bullet(v)) = A_X(v) < \infty$ (where $A_X(v)$ is the \textbf{log discrepancy} of $v$);
        \item $\Ec_n(\af_\bullet(v)) = \lct(\af_\bullet(v)) < \infty$;
        \item $v$ is a monomial valuation.
    \end{enumerate}
\end{namedthm*}
The chief difficulty in proving Theorem \hyperref[thm:intro-val]{B} is to show (i)/(ii)$\implies$(iii). When we have the equality $\lct(\af_\bullet(v)) = \Ec_{n}(\af_\bullet(v))$, we must have equality in both \eqref{eq:top} and \eqref{eq:bot}. We treat these as separate inputs to an inductive argument showing that $\bfr_\bullet(v)$ is the filtration associated to a monomial valuation, from which we deduce that $v$ is a monomial valuation. The difficulty is that a priori $\bfr_\bullet(v)$ may not define a valuation on $\bar{R}$ (Example \ref{ex:no-input-1}) and even when it does, that valuation may not be monomial (Example \ref{ex:no-input-2}).

In what follows, we refer to the \textbf{saturation} $\widetilde{\af}_\bullet$ of a filtration $\af_\bullet$ of $\mf$-primary ideals. The saturation (with respect to divisorial valuation orders) is a closure operation defined by \cite{blum2024convexitymultiplicitiesfiltrationslocal} which preserves the asymptotic invariants we consider (lct, divisorial valuations, and multiplicities, see Lemma \ref{lemma:sat-prop}). First, we argue that $\lct(\af_\bullet(v)) = \Ec_{n}(\af_\bullet(v))$ implies that both quantities equal the log discrepancy $A_X(v)$. We then have the equality
\begin{equation}\label{eqn:I1}
A_X(v) - \lct(\bar{R}, \bfr_\bullet(v)) = e_{n-1}(\af_\bullet(v))/e_{n}(\af_\bullet(v)).\tag{$\mathrm{In}_1$}
\end{equation}
This equality is used to show that the filtration $\bfr_\bullet(v)$ is saturated. When $v$ is a divisorial valuation, the key input is \cite[Theorem 3.5]{chen2025finitegenerationhigherrank}, which proves that a certain multigraded section algebra is reduced. When $v$ is quasi-monomial, we use a strategy appearing in  \cite{li2019stabilityvaluationshigherrational,blum2019uniquenesskpolystabledegenerationsfano,liu2022finitegenerationvaluationscomputing}. We use Dirichlet approximation to construct a fast-converging sequence of divisorial valuations $v_{\ab^{(j)}}\to v$ and use ACC for lc thresholds \cite{hacon2012acclogcanonicalthresholds} to show that 
\[A_X(v_{\ab^{(j)}}) - \lct(\bar{R}, \bfr_\bullet(v_{\ab^{(j)}})) = \frac{e_{n-1}(\af_\bullet(v_{\ab^{(j)}}))}{e_{n}(\af_\bullet(v_{\ab^{(j)}}))}\]
for $j\gg 0$. The divisorial case implies that the $\bfr_\bullet(v_{\ab^{(j)}})$ are saturated and convergence implies that $\bfr_\bullet(v)$ is saturated too. 

The second input is the equality
\begin{equation}\label{eqn:I2}
\Ec_{n-1}(\bfr_\bullet(v)) = \lct(\bar{R}, \bfr_\bullet(v)). \tag{$\mathrm{In}_2$}
\end{equation}
Our characterization in dimension $n-1$ then implies that the saturation of $\bfr_\bullet(v)$ is the filtration associated to a monomial valuation. 

The two inputs combine to show that $\bfr_\bullet(v)$ agrees with a monomial valuation filtration on the nose. From there, a monomial lifting lemma (Lemma \ref{lemma:lifting-monomials}) implies that $v$ itself is a monomial valuation.

We motivate the necessity of both inductive inputs by highlighting the two ways in which $\bfr_\bullet(v)$ can fail to be the filtration of a monomial valuation. In both examples below, let $R = \C[x,y,z]_{(x,y,z)}$ and let $h = z - \alpha x - \beta y$ where $\alpha,\beta\in \C$ are general.
   \begin{example}\label{ex:no-input-1}
       Let $v$ be the unique Rees valuation of $I = (x^2, y^3 + z^5, y^4)$, normalized so that $v(I) = 20$. Put $T:= y^3 + z^5$ and $\ab = (10,5,3,20)$. We can describe $v$ by writing each $f\in R$ as $f = \sum_{\bb\in \Z_{\geq 0}^4, 0\leq b_2\leq 2} \gamma_{\bb} x^{b_1}y^{b_2}z^{b_3}T^{b_4}$ with $\gamma_{\bb}\in \widehat{R}^\times\cup \{0\}$ and then setting $v(f) = \min\{\lr{\ab, \bb}: \gamma_\bb\neq 0\}$. We record:
       \begin{center}
       \begin{tabular}{c|c|c|c|c}
           $\lct(\af_\bullet(v))$ & $\lct(\bfr_\bullet(v))$ & $e_1(\af_\bullet(v))$ & $e_2(\af_\bullet(v))$ & $e_3(\af_\bullet(v))$\\\hline
            62/3&50/3&1/10&3/200&1/200
       \end{tabular}
       \end{center}
       In this case, we have $\lct(\bfr_\bullet(v)) = \Ec_2(\bfr_\bullet(v))$ but  $\lct(\bfr_\bullet(v)) < A_R(v) - \frac{e_2(\af_\bullet(v))}{e_3(\af_\bullet(v))}$. Correspondingly, $\widetilde{\bfr}_\bullet$ is the filtration associated to the monomial valuation on $R/(h)\cong \C[x,y]_{(x,y)}$ with $\mathrm{weight}(x)=10$ and $\mathrm{weight}(y)=\frac{20}{3}$, but $\bfr_\bullet\subsetneq \widetilde{\bfr}_\bullet$: we have $\af_{20/3} = (x, y^2, yz, z^3)$, so $y\notin (x, y^2)=\bfr_{20/3}$.
   \end{example}
   \begin{example}\label{ex:no-input-2}
       Let $w$ be the unique Rees valuation of $J = (x^2 + y^3, y^4, z^5)$, normalized so that $w(J) = 40$. Put $U = x^2 + y^3$, $\ab = (15, 10, 8, 40)$. We can describe $w$ by writing each $f\in R$ as $f = \sum_{\bb\in \Z_{\geq 0}^4, 0\leq b_1\leq 1} \gamma_\bb x^{b_1}y^{b_2}z^{b_3}U^{b_4}$ with $\gamma_\bb\in \widehat{R}^\times \cup \{0\}$ and setting $w(f) = \min\{\lr{\ab, \bb}: \gamma_\bb\neq 0\}$. We record:
              \begin{center}
       \begin{tabular}{c|c|c|c|c}
           $\lct(\af_\bullet(w))$ & $\lct(\bfr_\bullet(w))$ & $e_1(\af_\bullet(w))$ & $e_2(\af_\bullet(w))$ & $e_3(\af_\bullet(w))$\\\hline
            \(124/3\)&	\(100/3\)	&\(1/20\)&\(1/200\)	&\(1/1600\)
       \end{tabular}
       \end{center}
       In this case, we have $\lct(\bfr_\bullet(w)) > \Ec_2(\bfr_\bullet(w))$. Whereas $\bfr_\bullet(w)$ is saturated, it is the filtration associated with the unique Rees valuation $\bar{w}$ of $J\cdot R/(h) =(x^2 +y^3, y^4)$, normalized so that $\bar{w}(J\cdot R/(h)) = 40$.
   \end{example}

\subsection{Structure of the paper}
In Section \ref{sec:2}, we give background on valuations and filtrations, establish our conventions, and prove a small number of standard lemmas. In Section \ref{sec:3}, we write our short inductive proof of Demailly--Pham's inequality. Section \ref{sec:4} is the technical heart of the paper, in which we prove the main theorem using the outline above and deduce Theorem \hyperref[thm:intro-val]{B}. In Section \ref{sec:5}, we prove two extensions of the main theorem: first, bootstrapping off the case that $(R, \mf)$ is a local ring of a smooth $k$-variety, we prove the main theorem when $(R, \mf)$ is an arbitrary excellent regular local $\Q$-algebra. Second, for valuations on $R$ whose center has codimension $l < \dim R$, we use a strategy from \cite{baily2026homogeneousidealsminimalsingularity} to show that $\Ec_l(\af_\bullet(v)) = A_R(v)$ if and only if $v$ is a monomial valuation, confirming Conjecture 6.3 in op. cit. These extensions are recorded in Theorem \ref{thm:gen-main}.
\subsection{Related work and priority}
The results of this article were obtained independently from a recent preprint by Pham \cite{hiep2026mixedmongeamperemassesreal}, who also proves the conjecture of Bivi\`a-Ausina (Corollary 1.2 in op. cit.) and an analogue of Theorem \hyperref[thm:intro-val]{B} in the analytic setting (Theorem C in op. cit.). Though both articles study the filtration associated to a valuation $v$, the approaches otherwise appear to diverge: whereas Pham studies the \textit{restriction} of $v$ to a flag of polynomial subrings $\C[x_1]\subseteq \C[x_1,x_2]\subseteq \dots \subseteq \C[x_1,\dots, x_n]$ (\S14.2.2 in op. cit.) using techniques from pluripotential theory, the present article studies the \textit{quotient} filtration $\bfr_\bullet(v)$ on $R/(h)$ using techniques from birational geometry and K-stability. 

To the best of our knowledge, the characterization of monomial valuations with lower-height centers (Theorem \ref{thm:gen-main}) is new.
\subsection{AI use disclosure} 
A significant input to this article was a draft produced by GPT-6 Astra. The author initially prompted Astra to resolve \cite[Conjecture 6.2 or 6.3]{baily2026homogeneousidealsminimalsingularity}; Astra resolved\footnote{Original document at \href{https://bbaily.github.io/astra.pdf}{https://bbaily.github.io/astra.pdf}.} Conjecture 6.2. In contrast, this article resolves the stronger Conjecture 6.3 in \cite{baily2026homogeneousidealsminimalsingularity}. Astra's write-up was a blueprint for the key Lemmas \ref{lemma:pham}, \ref{lemma:lifting-monomials}, \ref{lemma:divisorial-setup}, and \ref{lemma:saturation}. 

The author used Astra (versions 6, 6.2, and 6.3) and Claude Opus 5.5 for proofreading and further mathematical discussions, but this article contains no AI-generated text: the author wrote or rewrote all proofs, spent several months editing this article for clarity, and vouches for the correctness of all claimed results.
\subsection{Acknowledgments} The author thanks Kevin Tucker for feedback on multiple versions of this article and thanks Mircea Musta\c{t}\u{a} and Karen Smith for helpful discussions.
\section{Preliminaries}\label{sec:2}
\subsection{Valuations}
We begin by recalling the setting and foundational results from 
\cite{jonsson_valuations_2012}.
\begin{notation}
    Let $X$ be a $\Q$-scheme which is regular, excellent, separated, and connected. By a \textbf{valuation} on $X$ we mean a real valuation $v: K(X)^\times \to \R$ such that $\Oc_v:=\{0\}\cup \{f\in K(X): v(f)\geq 0\}$ dominates a local ring $\Oc_{X,\xi}$ of $X$. The point $\xi$ is called the \textbf{center} of $v$ on $X$ and denoted by $c_X(v)$; this point is unique because $X$ is separated. For the space of valuations on $X$ (endowed with the pointwise convergence topology), we use the notation $\Val_X$, and we use $\Val_{X,\xi}$ for the subspace of valuations with center $\xi$.

    When $R$ is an excellent regular integral $\Q$-algebra, we abuse notation and associate $R$ with $\Spec R$: for instance, the center of $v$ on $R$, which is the prime ideal $\{f\in R: v(f)>0\}$, is denoted by $c_R(v)$.
\end{notation}
\begin{example}
    Divisors on birational models of $X$ comprise an important source of valuations that arise naturally in the study of singularities in the minimal model program. If $\pi: Y\to X$ is a birational map with $Y$ normal and $E\subseteq Y$ a prime divisor, then $\ord_E$ defines a valuation on $K(Y) = K(X)$, whose center $c_Y(\ord_E)$ on $Y$ is the generic point $\eta$ of $E$ and whose center on $X$ is $c_X(\ord_E) = \pi(\eta)$. The collection of all such valuations, together with their scalar multiples, is denoted by $\mathrm{DivVal}_X$.
\end{example}
We define the log canonical threshold. For more background on this invariant, see \cite{pragacz_impanga_2012}.
\begin{defn}
    Let $Z\subseteq X$ be a closed subscheme with defining ideal $I_Z$. The \textbf{log canonical threshold} of the pair $(X, Z)$ at $\xi$, denoted $\lct_\xi(X, Z)$, is the quantity
    \begin{equation}\label{eqn:defLCT}
    \inf_{\substack{\pi: Y\to X \text{ proper birational }\\ \xi\in \pi(E)\\ \ord_E(I_Z)>0}} \frac{1 + \ord_E(K_{Y/X})}{\ord_E(I_Z)},
    \end{equation}
    and $\lct_\xi(X,Z):=\infty$ when $\xi\notin Z$. The infimum is taken over all maps $\pi$ such that $Y$ is regular. This can be denoted by $\lct(\Oc_{X,\xi}, I_Z\Oc_{X,\xi})$ or $\lct(I_Z\Oc_{X,\xi})$ when the ambient ring is clear. 
    
    Rather than considering all birational models in \eqref{eqn:defLCT}, it suffices (cf. \cite[Theorem 9.2.18]{lazarsfeld_positivity_2004}) to consider a single \textit{log resolution}. 
\end{defn}
There is also the notion of the \textit{global} lct, which is the infimum over all $\xi\in Z$ of $\lct_\xi(X,Z)$. 

\begin{defn}\label{defn:divisorial-logdisc}
    The quantity $1+\ord_E(K_{Y/X})$ of \eqref{eqn:defLCT} is called the \textbf{log discrepancy} of the valuation $\ord_E$ and denoted $A_X(\ord_E)$. 
\end{defn}
Following \cite{jonsson_valuations_2012}, one can extend this definition to an arbitrary valuation in $\Val_X$. First, we define quasi-monomial valuations.
\begin{defn}[\cite{jonsson_valuations_2012}, \S3.1]
    Let $Y$ be a regular scheme, $D$ a reduced simple normal crossings (snc) divisor on $Y$, and $\pi: Y\to X$ a proper birational map which is an isomorphism away from $D$. The pair $(Y, D)$ is called a \textbf{log-smooth} model of $X$. 
    
    For a point $\eta\in D$, choose local coordinates $y_1,\dots, y_r$ for $\Oc_{Y,\eta}$ such that $D = \mathrm{div}(y_1\dots y_l)$ near $\eta$. For $\ab\in \R^r_{\geq 0}$, we define $\val_{\yb, \ab}: K(X)^\times\to \R$ by describing its restriction to $\Oc_{Y,\eta}$. For nonzero $f\in \Oc_{Y,\eta}$, write 
    \begin{equation}\label{eqn:completion-expression}
    f = \sum_{\bb\geq 0} \gamma_\bb \yb^\bb,\qquad \gamma_\bb\in \left(\widehat{\Oc_{Y,\eta}}\right)^\times\cup \{0\}
    \end{equation}
    and define $\val_{\yb, \ab}(f) = \min\{\ab\cdot \bb: \gamma_\bb\neq 0\}$, which is well-defined by \cite[Equation (3.2)]{jonsson_valuations_2012}. 
    
    Replacing $\eta$ by the generic point of the stratum $y_1=\dots = y_l=0$, we can always assume $l = r$. In this case, the subspace $\mathrm{QM}_\eta(Y, D)\subseteq \Val(X)$ denotes the space of all such $\val_{\yb,\ab}$. We let $\mathrm{QM}(Y, D)$ denote the space $\bigcup_\eta \mathrm{QM}_\eta(Y,D)$. Additionally, define $\mathrm{QM}^+_\eta(Y, D)$ to be the set of all $\val_{\yb, \ab}$ such that $\ab\in \R_{>0}^r$.
\end{defn}
A \textbf{monomial valuation} is a valuation in $\mathrm{QM}(X,D)$ for some snc divisor $D$ on $X$. 
\begin{example}\label{ex:monomial-extn}
	Let $X = \Spec R$ where $(R, \mf)$ is a local ring. If $v = \val_{\yb, \ab}\in \mathrm{QM}(X,D)$ for some snc divisor $D$, we may write $D = \mathrm{div}(y_1\dots y_r)$ for some part of a regular system of generators $\yb = y_1,\dots, y_r$ for $\mf$. We may always complete to $\yb' = y_1,\dots, y_r, y_{r+1},\dots, y_n$, set $D' = \mathrm{div}(y_1\dots y_n)$, and set $\ab' = \ab_1,\dots, \ab_r, 0,\dots, 0$; we have $\val_{\yb,\ab} = \val_{\yb',\ab'}\in \mathrm{QM}(X, D')$.

    Even more concretely: let $R = k\llbracket x, y, z\rrbracket$, set $D = \mathrm{div}(xyz)$ and set $v = \mathrm{val}_{(x,y,z), (1,3,0)}$. We have  $v\in \mathrm{QM}_{(x,y,z)}(R,D)\setminus \mathrm{QM}^+_{(x,y,z)}(R,D)$. If $f = x^9 + x^2y^2z^2 + y^3$, then $v(f) = \min(9, 8, 9) = 8$.
\end{example}
Finally, we describe the log discrepancy for a general valuation below. In what follows, we will freely use the stated properties.
\begin{theorem}[\cite{jonsson_valuations_2012}, construction and properties of the log discrepancy]\label{thm:disc-prop}
    There exists a function $A_X: \mathrm{Val}_X\to [0, \infty]$ which satisfies the following properties:
    \begin{enumerate}[(i)]
        \item On $\mathrm{DivVal}_X$, we have $A_X(\ord_E) = 1 + \ord_E(K_{Y/X})$ as in Definition \ref{defn:divisorial-logdisc}.
        \item For all $v\in \Val_X$ and $\lambda > 0$, we have $A_X(\lambda v) = \lambda A_X(v)$.
        \item Let $(Y,D)$ be a log-smooth model of $X$. Let $\eta\in D$ be a point such that $D = \mathrm{div}(y_1\dots y_r)$ near $\eta$. For any $\ab\in \R^r_{\geq 0}$, this function $A_X$ satisfies
    \[
    A_X(\val_{\yb, \ab}) = a_1A_X(\ord_{y_1}) + \dots + a_rA_X(\ord_{y_r}).
    \]
    \item The function $A_X$ is lower semicontinuous.
    \end{enumerate}
    Moreover, there are continuous \textbf{retraction maps} $r_{(Y, D)}: \mathrm{Val}_X \to \mathrm{QM}(Y,D)$. These are described by setting $r_{(Y, D)}(v) = w$, where $w\in \mathrm{QM}(Y, D)$ is the unique valuation which satisfies $w(D_i) = v(D_i)$ for each irreducible component $D_i$ of $D$ and such that $c_Y(v)\in \overline{\{c_Y(w)\}}$. We have
    \begin{itemize}
        \item[(v)] For all $v\in \mathrm{Val}_X$, we have $A_X(r_{(Y,D)}(v)) \leq A_X(v)$ with equality if and only if $v = r_{(Y,D)}(v)$ if and only if $v\in \mathrm{QM}(Y,D)$.
        \item[(vi)] For arbitrary $v\in \mathrm{Val}_X$, we have $A_X(v) = \sup_{(Y,D)} {A_X(r_{(Y,D)}(v))}$.
    \end{itemize}
\end{theorem}

\subsection{Preliminaries on filtrations}
We recall a notion of a filtration of ideals following \cite{blum2024convexitymultiplicitiesfiltrationslocal}.
\begin{defn}\label{defn:filt}
    Let $(R, \mf)$ be a local ring. A \textbf{filtration} $\af_\bullet$ of ideals on $R$ is a sequence $\{\af_\lambda\}_{\lambda \in \R}$ such that:
    \begin{enumerate}[(i)]
        \item For all $\lambda\leq 0$ we have $\af_\lambda = R$;
        \item For all $\lambda, \mu \in \R$ we have $\af_\lambda \af_\mu\subseteq \af_{\lambda+\mu}$;
        \item \textbf{} For all $\lambda < \mu$, we have $\af_\mu\subseteq \af_\lambda$;
        \item For each $\lambda\in \R$, there exists $\varepsilon>0$ such that $\af_\lambda = \af_{\lambda - \varepsilon}$.
    \end{enumerate}
    If $\af_\lambda$ is $\mf$-primary for all $\lambda>0$, then we say $\af_\bullet$ is an $\mf$-\textbf{filtration}. If there exists an ideal $J\subseteq R$ and real numbers $C_1, C_2>0$ such that $J^{\ceil{C_1\lambda}}\subseteq \af_\lambda \subseteq J^{\floor{C_2\lambda}}$ for all $\lambda \gg 0$, then we say that $\af_\bullet$ is $J$-\textbf{linearly bounded}. In the case that $J=\mf$ we simply say that $\af_\bullet$ is a \textbf{linearly bounded $\mf$-filtration}.
\end{defn}
The first and most natural example is the filtration associated to a valuation. 
\begin{example}\label{ex:valn}
    Let $(R, \mf)$ be an excellent regular local $\Q$-algebra and $v: R\setminus \{0\} \to \R_{\geq 0}$ a valuation. We define a filtration $\af_\bullet(v)$ by setting $\af_\lambda(v) = \{f\in R: v(f)\geq \lambda\}$. The axioms (i)-(iii) hold by construction and (iv) by the fact that the value semigroup $v(R)$ is discrete (see \cite[Theorem 2.1]{cutkosky2008growthrank1valuation}). When $R$ is the local ring of a smooth variety and $A_R(v) < \infty$, the filtration $\af_\bullet(v)$ is $c_R(v)$-linearly bounded by
    Lemma \ref{lemma:excellent-blum} (or, for a more standard reference, Izumi's inequality \cite[Proposition 5.10]{jonsson_valuations_2012} together with a comparison between ordinary and symbolic powers \cite{Hochster_2002}).
\end{example}
\begin{lemma}[cf. \cite{ein2002uniformapproximationabhyankarvaluation}]\label{lemma:excellent-blum}
    Let $(R, \mf)$ be an excellent regular local $\Q$-algebra and let $v$ be a valuation with $A:= A_R(v)<\infty$. Then for all $\lambda\geq 0$ and integers $r,s>0$, we have
    \[
    \af_{r\lambda/s}^s(v) \subseteq \af_{\lambda - A}^r(v).
    \]
\end{lemma}
\begin{proof}
    If $\lambda\leq A$ then the result is trivial, so we assume $\lambda>A$. For $q \in \Z^+$, let $\af_q:= \af_{q\lambda/s}(v)$. Define the asymptotic multiplier ideals associated to $\af_\bullet$ as $\bfr_q:= \Jc(\af_\bullet^q)$. By \cite[Proposition 6.2]{jonsson_valuations_2012}, we have
    \[
    \af_{r\lambda/s}^s(v) \subseteq \af_{r\lambda}(v) = \af_{rs}\subseteq \bfr_{rs} \subseteq \bfr_s^r \subseteq \af_{\lambda-A}(v)^r.
    \]
    The final containment follows from the fact that $v(\bfr_s) \geq sv(\af_\bullet) - A = \lambda-A$.
\end{proof}

Property (ii) of a filtration, together with the observations \cite[Lemmas 2.3 and 2.6]{jonsson_valuations_2012}, allows us to extend invariants of ideals like the Hilbert-Samuel multiplicity $e(\af)$ to an \textit{asymptotic} invariant of a filtration.
\begin{defn}\label{defn:mult-vol}
    Let $(R, \mf)$ be a regular local $\Q$-algebra of dimension $n$.
    Let $\af_\bullet$ be an $\mf$-filtration on $R$. The \textbf{multiplicity} of $\af_\bullet$, denoted $e(\af_\bullet)$, is defined as 
    \begin{equation}\label{eq:mult-vol}
    e(\af_\bullet) = \lim_{\lambda\to\infty} \lambda^{-n}e(\af_\lambda) = \lim_{\lambda\to\infty} n!\lambda^{-n}\ell_R(R/\af_\lambda);
    \end{equation}
    the two limits agree by \cite{mustata_multiplicities_2002}. Here, $\ell_R(-)$ denotes the \textit{length} of a finite-length $R$-module.
\end{defn}
\begin{remark}\label{rmk:integer-real}
    Note that the ``multiplicity$=$volume'' result of op. cit. is only for the $\Z^+$-indexed subsequence of $\af_\bullet$, but limits like those in \eqref{eq:mult-vol} can be computed by considering only integer $\lambda$. Concretely, for any real number $\alpha$ and any monotone function $f$ such that $\lim_{\substack{m\to\infty\\m\in \Z^+}}m^\alpha f(m)$ exists, we have (WLOG when $\alpha \leq 0$ and $f$ is increasing)
   \begin{equation}\label{eq:integer-real}
    \lim_{\substack{m\in \Z^+\\m\to\infty}} m^\alpha f(m) = \lim_{\lambda\to\infty} \ceil{\lambda}^\alpha f(\floor{\lambda})
    \leq \lim_{\lambda\to\infty} \lambda^\alpha f(\lambda) \leq \lim_{\lambda\to\infty} \floor{\lambda}^\alpha f({\ceil{\lambda}}) = \lim_{\substack{m\in \Z^+\\m\to\infty}} m^\alpha f(m).
    \end{equation}
    There are many other cases where authors working in this subject study $\Z$-graded sequences of ideals instead of $\R$-graded sequences; these may be referred to as \textit{graded sequences of ideals} \cite{jonsson_valuations_2012} or \textit{filtrations} \cite{cutkosky2021multiplicitiesmixedmultiplicitiesarbitrary}. $\Z$-graded sequences of ideals, unfortunately, are not convenient for dealing with valuations of higher rational rank, so we must use the full $\R$-graded sequence. Our choice to use the term \textit{filtration} follows \cite{blum2024convexitymultiplicitiesfiltrationslocal}. 

    This difference in convention aside, we will use results about asymptotic invariants of $\Z$-graded sequences interchangeably with results about asymptotic invariants of filtrations just as in Definition \ref{defn:mult-vol}. The point is that when the integer limit
    exists, it coincides with the real limit by \eqref{eq:integer-real}.
\end{remark}
In the case of a valuation filtration, the quantity $e(\af_\bullet(v))$ coincides with the \textbf{volume} $\vol(v)$ as defined in \cite{ein2002uniformapproximationabhyankarvaluation}, which denotes the right-hand side of \eqref{eq:mult-vol}.
\begin{defn}
    Let $\mathrm{Val}_{R, \mf}^+$ denote the collection of valuations $v\in \mathrm{Val}_R$ with $c_R(v) = \mf$ and $\vol(v) > 0$. By Example \ref{ex:valn}, $\mathrm{Val}^+_{R,\mf}$ contains the set of valuations in $\mathrm{Val}_{R,\mf}$ with finite log discrepancy, but this inclusion is in general strict \cite[Remark A.4]{favre_tree_2004}.
\end{defn}

More generally, we define the mixed multiplicities of a filtration, which coincide with the quantities $\alpha_i(v)$ of \cite{boucksom_refinement_2014}.
\begin{defn}\label{defn:mixed-mult}
    Let $(R, \mf)$ be an 
    $n$-dimensional local ring and $I\subseteq R$ with $\sqrt{I}= \mf$. Risler and Teissier proved \cite[Theorem 17.4.2]{huneke_integral} that the function $e(I^r\mf^s)$ is a homogeneous polynomial of degree $n$ in the inputs $r,s$. There exist positive integers $e_0(I),\dots, e_n(I)$ such that 
    \[
    e(I^r\mf^s) = \sum_{i=0}^n {n\choose i} e_i(I)r^is^{n-i}.
    \]
    When $I$ is not necessarily $\mf$-primary, for each $0\leq j\leq \codim(I)$ we define\footnote{In the non-$\mf$-primary case, these should be distinguished from other notions of mixed multiplicity (e.g. Achilles--Manaresi). One thing to keep in mind is that $e_j(I)$ is defined only in the range $0\leq j\leq \codim(I)$ and $\infty$ otherwise, whereas other mixed multiplicity sequences may extend past the height and up to one less than the \textit{analytic spread}.} $e_j(I) = \sup_{r>0} e_j(I + \mf^r)$ \cite{bivia-ausina_joint_2008}.

    Suppose now that $(R, \mf)$ is an $n$-dimensional local ring. Let $J\subseteq R$ be an ideal and $\af_\bullet$ a $J$-linearly bounded filtration. For $0\leq j\leq \codim(J)$ we define
    \[
    e_j(\af_\bullet) = \lim_{\lambda\to\infty} \lambda^{-j} e_j(\af_\lambda).
    \]
\end{defn}
Crucially, the quantities $e_j$ can be computed by taking hyperplane sections, due to Risler and Teissier in the $\mf$-primary case \cite{Tei73} and Bivi\`a-Ausina \cite{bivia-ausina_joint_2008} in general. 
\begin{theorem}[\cite{huneke_integral}, Corollary 17.4.7 and \cite{baily2026homogeneousidealsminimalsingularity}, Proposition 2.37]
    Let $(R, \mf)$ be a regular local ring such that $R/\mf$ is infinite and $I\subseteq R$ an ideal of height $l$. Let $n = \dim R$. There exists a Zariski-dense open subset $U\subseteq (\mf/\mf^2)^n$ such that for all $h_1,\dots, h_n \in \mf$ with $(\bar{h}_1,\dots, \bar{h}_n)\in U$ and all $0\leq j\leq j' \leq l$, we have 
    \[
    e_j\left(I\right) = e_j\left(I\cdot \frac{R}{(h_{j'+1},\dots, h_n)}\right) = e\left(I\cdot \frac{R}{(h_{j+1},\dots, h_n)}\right).
    \]
\end{theorem}
The hyperplane section formula makes many properties of $e_j(-)$ (and subsequently $\Ec_l(-)$, see Definition \ref{defn:DPEL}) much more transparent. For instance, it is not at all apparent that the $e_j$ are even all \textit{positive}. 
\begin{lemma}\label{lemma:basic_e_j}
    Let $(R, \mf)$ be a regular local ring and $I\subseteq R$ an ideal of height $l$. 
    \begin{enumerate}
        \item We have $e_0(I) = 1, e_1(I) = \ord_\mf(I)$, and if $l=n$ then $e_n(I) = e(I)$.
        \item The sequence $e_0(I),\dots, e_l(I)$ is \textit{log convex}: we have \[\frac{e_0(I)}{e_1(I)} \geq \frac{e_1(I)}{e_2(I)} \geq \dots \geq \frac{e_{l-1}(I)}{e_l(I)}.\] 
        \item We have $e_j(I^m) = m^je_j(I)$ for all $1\leq j\leq l$ and all $m\in \Z^+$.
        \item If $I\subseteq J$ are ideals, then $e_j(I)\geq e_j(J)$ for each $1\leq j\leq l$. 
        \item We have $e_j(I) = e_j(\bar{I})$.
    \end{enumerate}
\end{lemma}
\begin{proof}
    See e.g. \cite{baily2026homogeneousidealsminimalsingularity}, Proposition 2.37.
\end{proof}
We define the Demailly--Pham invariant:
\begin{defn}\label{defn:DPEL}
    Let $(R, \mf)$ be a regular local ring and $I\subseteq R$ an ideal. For any $1\leq l\leq \codim(I)$, we define
    \[
    \Ec_l(I) = \frac{1}{e_1(I)} + \dots + \frac{e_{l-1}(I)}{e_l(I)}.
    \] 
    If $\af_\bullet$ is an $I$-linearly bounded filtration, we define
    \[
    \Ec_l(\af_\bullet) := \lim_{\lambda\to\infty} \lambda \Ec_l(\af_\lambda) = \frac{e_0(\af_\bullet)}{e_1(\af_\bullet)} + \dots + \frac{e_{l-1}(\af_\bullet)}{e_l(\af_\bullet)}.
    \]
\end{defn}

\begin{lemma}[\cite{bivia-ausina_log_2016}]\label{lemma:nonfilt-DP-rees}
    Let $(R, \mf)$ be a regular local ring of dimension $n$. Let $1\leq l\leq n$ and let $I\subseteq J\subseteq R$ be ideals of height at least $l$. Then $\Ec_l(I)\leq \Ec_l(J)$ with equality if and only if $e_j(I) = e_j(J)$ for all $1\leq j\leq l$. 
\end{lemma}
\begin{defn}[\cite{jonsson_valuations_2012}]
    Let $(R, \mf)$ be an excellent regular local $\Q$-algebra and $\af_\bullet$ a filtration. Then the log canonical threshold of $\af_\bullet$ is defined by
    \[
    \lct(\af_\bullet) = \lim_{\lambda\to\infty} \lambda \lct(\af_\lambda) = \sup_\lambda \lambda \lct(\af_\lambda) \in [0, \infty].
    \]
    Additionally, let $v: R\setminus \{0\} \to \R_{\geq 0}$ be a valuation. We define 
    \[
    v(\af_\bullet) = \lim_{\lambda\to\infty} \lambda^{-1}v(\af_\lambda) = \inf_\lambda \lambda^{-1}v(\af_\lambda).
    \]
    Lastly, we define the \textbf{multiplier ideal} of a filtration: 
    we have 
    \[
    \Jc(\af_\bullet^t) := \sup_{\lambda>0} \Jc(\af_\lambda^{t/\lambda}).
    \]
\end{defn}

\begin{theorem}[\cite{jonsson_valuations_2012}, Theorem A]\label{thm:MJA}
    Let $(R, \mf)$ be an excellent regular local $\Q$-algebra and $\af_\bullet$ a filtration with $\lct(\af_\bullet) < \infty$. Then we have
    \[
    \lct(\af_\bullet) = \inf_{v\in \mathrm{DivVal}_R}\frac{A_R(v)}{v(\af_\bullet)} = \inf_{\substack{v\in \mathrm{Val}_R\\ A_R(v) < \infty}} \frac{A_R(v)}{v(\af_\bullet)}.
    \]
    Moreover, there exists a valuation $v\in \mathrm{Val}_R$ such that $\lct(\af_\bullet) = A_R(v)/v(\af_\bullet)$. 
\end{theorem}
The above theorem is proven for $\Z$-graded sequences of ideals, but generalizes straightforwardly as $v(\af_\bullet), \lct(\af_\bullet)$ can be computed on the subsequence $\{\af_t\}_{t\in \Z^+}$.

It is convenient to concentrate on the case that $(R, \mf)$ is the local ring of a smooth variety over an uncountable algebraically closed field. To that end, we note that the invariants we consider are well-behaved under completion and field extension.
\begin{lemma}\label{lemma:extension-basic}
    Let $\varphi: (R, \mf)\to (S, \nf)$ be a regular and faithfully flat map of excellent regular local $\Q$-algebras with $\mf S = \nf$. Let $\af_\bullet$ be a filtration of ideals on $R$ and let $\bfr_\bullet$ be the filtration on $S$ defined by $\bfr_\lambda = \af_\lambda S$. If $J$ is an ideal of $R$ such that $\af_\bullet$ is $J$-linearly bounded, then 
    \begin{enumerate}
        \item $e_j(\af_\bullet) = e_j(\bfr_\bullet)$ for all $1\leq j\leq \codim(J)$;
        \item $\Ec_l(\af_\bullet) = \Ec_l(\bfr_\bullet)$ for all $1\leq l\leq \codim(J)$;
        \item $\Jc(\af_\bullet^t)S = \Jc(\bfr_\bullet^t)$;
        \item $\lct(\af_\bullet) = \lct(\bfr_\bullet)$.
    \end{enumerate}
\end{lemma}
\begin{proof}
    It suffices to prove each of (1)-(4) at the level of ideals, which is \cite[Proposition 2.43 (2)]{baily2026homogeneousidealsminimalsingularity} for (1)-(2) and \cite[Proposition 1.9]{jonsson_valuations_2012} for (3)-(4).
\end{proof}

\begin{example}\label{example:monomial-is-sharp}
Let $(R, \mf)$ be a regular local ring, $D = \mathrm{div}(y_1\dots y_l)$ an snc divisor, and $\eta$ the generic point of $V(y_1,\dots, y_l)$. Let $v\in \mathrm{QM}_\eta^+(R, D)$ and let $a_i := v(y_i)$ for $1\leq i\leq l$. Then  $\Ec_l(\af_\bullet(v)) = a_1+\dots + a_l$. To see this, pass to $\widehat{R}$ and compute 
\[
\lambda \Ec_l(\overline{(y_1^{\ceil{\lambda/a_1}},\dots, y_l^{\ceil{\lambda/a_l}}}))\leq \lambda \Ec_l(\af_\lambda(v)) \leq \lambda \Ec_l(\overline{(y_1^{\floor{\lambda/a_1}},\dots, y_l^{\floor{\lambda/a_l}}}))
\]
The claim follows from applying \cite[Lemma 3.8]{baily2026homogeneousidealsminimalsingularity} (after decompleting) and taking the limit as $\lambda\to\infty$. In fact, after supposing $a_1\geq \dots \geq a_l$, we get the stronger result that $a_j = \frac{e_{j-1}(\af_\bullet(v))}{e_j(\af_\bullet(v))}$ for all $1\leq j\leq l$.
\end{example}

We record one property of the lct which we could not find in the literature at this level of generality. The key input under the hood is the summation formula for the multiplier ideal $\Jc(-)$.
\begin{lemma}\label{lemma:exc-subadd}
    Let $R$ be an excellent regular $\Q$-algebra, $\pf\subseteq R$ a prime ideal, and $\af, \bfr$ ideals of $R$. Then $\lct_\pf(\af+\bfr)\leq \lct_\pf(\af) + \lct_\pf(\bfr)$.
\end{lemma}
\begin{proof}
	The case of a finite type algebra over a characteristic zero field follows from  \cite[Theorem 0.1 (2)]{takagi_formulas_2006} or alternatively by using \cite[Property 1.20]{pragacz_impanga_2012} and changing fields. More generally, \cite[Proposition 2.7]{de_Fernex_limits_2009} implies it suffices to prove the claim when $R = \widehat{R_\pf}^{\pf R_\pf}$. First assume that $\sqrt{\af},\sqrt{\bfr}$ contain $\pf$. In this case, identify $R\cong \kappa(\pf)\llbracket x_1,\dots, x_r\rrbracket$ and $A = \kappa(\pf)[x_1,\dots, x_r]$, then compute
    \[
    \lct_\pf(\af + \bfr) = \lct_\pf(\af\cap A + \bfr\cap A) \leq \lct_\pf(\af\cap A) + \lct_\pf(\bfr\cap A) = \lct_\pf(\af) + \lct_\pf(\bfr),
    \]
    where the two equality steps are by Proposition 2.7 in op. cit. and the inequality by the variety case. The $\pf\subseteq \sqrt{\af}\cap\sqrt{\bfr}$ case together with Proposition 2.5 of op. cit. then implies
    \[
    \lct_\pf(\af + \bfr) = \lim_{d\to\infty} \lct_\pf(\af + \bfr + \pf^d) \leq \lim_{d\to\infty}(\lct_\pf(\af + \pf^d) + \lct_\pf(\bfr + \pf^d)) = \lct_\pf(\af) + \lct_\pf(\bfr).\qedhere
    \]
\end{proof}
\subsection{The saturation of an \texorpdfstring{$\mf$}{m}-filtration}
Following Blum, Liu, and Qi, we define the \textbf{saturation} of an $\mf$-filtration. 
\begin{defn}[\cite{blum2024convexitymultiplicitiesfiltrationslocal}]\label{defn:sat}
    Let $(R, \mf)$ be an excellent regular local $\Q$-algebra and $\af_\bullet\subseteq R$ an $\mf$-filtration. We define the saturation of $\af_\bullet$, denoted by $\widetilde{\af}_\bullet$, by 
    \[
    \widetilde{\af}_{\lambda} = \{f\in \mf: v(f) \geq \lambda v(\af_\bullet) \text{ for all }v\in \mathrm{DivVal}_{R,\mf}\}
    \]
   when $\lambda > 0$ and $\widetilde{\af}_\lambda = R$ otherwise. If $\af_\bullet = \widetilde{\af}_\bullet$, we say $\af_\bullet$ is \textbf{saturated}. 
\end{defn}
\begin{example}\label{ex:ratl-intl}
    Let $(R, \mf)$ be an excellent regular local $\Q$-algebra and $I\subseteq R$ an ideal. For a positive rational number $r/s$, we define the \textbf{rational power} $\overline{I^{r/s}}$ to be the set of all $f\in R$ such that $f^s\in \overline{I^r}$. 
    
    These ideals arise naturally in the context of saturation. When $I$ is $\mf$-primary, define an $\mf$-filtration $I^\bullet\subseteq R$ by $I^\lambda = I^{\ceil{\lambda}}$ for $\lambda >0$ and $I^\lambda = R$ for $\lambda \leq 0$. In the saturated filtration, the ideal $\widetilde{I}^{r/s}$ is equal to the rational power $\overline{I^{r/s}}$.
\end{example}
This next result says that the filtrations $\overline{I^{r/s}} + \mf^N$ and $\overline{(I+\mf^M)^{r/s}}$ are cofinal, which will be of use in Section \ref{sec:5}.
\begin{lemma}\label{lemma:rational-integral}
    Let $(R, \mf)$ be an excellent regular local $\Q$-algebra and $I\subseteq R$ an ideal. Fix positive integers $r,s$. For any $N\geq 0$, there exists $M_0\gg0$ such that $\overline{(I+ \mf^M)^{r/s}}\subseteq \overline{I^{r/s}} + \mf^N$ for all $M\geq M_0$.
\end{lemma}
\begin{proof}
    The first observation is that for any ideal $I\subseteq R$, we have an equality of rational powers of ideals
    \begin{equation}\label{eq:intl-ratl-krull}
    \overline{I^{r/s}} = \bigcap_{M\geq 0} \overline{(I+\mf^M)^{r/s}}.
    \end{equation}
    The containment $\subseteq$ of \eqref{eq:intl-ratl-krull} is clear. For the reverse, we appeal to the $r/s = 1$ case which is \cite[Corollary 6.8.5]{huneke_integral}. If $x^s \in \overline{(I+\mf^M)^r}$ for all $M>0$, then
    \[
    x^s\in \bigcap_{M\geq 0} \overline{(I+\mf^M)^r}\subseteq \bigcap_{M\geq 0}\overline{(I^r + \mf^M)} = \overline{I^r},
    \]
    hence $x\in \overline{I^{r/s}}$. 
    
    For the effective version, we note that rational powers commute with completion, which follows from \cite[Proposition 2.14]{bisui2025rationalpowersinvariantideals}. Chevalley showed \cite[Exercise 9.11]{huneke_integral} that any decreasing sequence of $\mf$-primary ideals $J_n$ with $\bigcap_n J_n = (0)$ must be cofinal with the powers of the maximal ideal. Applying this result to the images of the ideals $\overline{(I^+ \mf^M)^{r/s}}$ in $\widehat{R/\overline{I^{r/s}}}$ implies the claim for $\widehat{R}$; faithful flatness of $R\to\widehat{R}$ implies the same for $R$.
\end{proof}

The following lemma records some basic properties of saturation, proven in \cite{blum2024convexitymultiplicitiesfiltrationslocal}, which we use freely throughout.
\begin{lemma}[Properties of saturation]\label{lemma:sat-prop}
    Let $(R, \mf)$ be an excellent regular local $\Q$-algebra and $\af_\bullet\subseteq R$ an $\mf$-filtration. We have
    \begin{itemize}
        \item[(i)] When $\af_\bullet$ is linearly bounded, $\widetilde{\af}_\bullet$ is a saturated $\mf$-filtration containing $\af_\bullet$.
        \item[(ii)] For all $v\in \mathrm{Val}_{R,\mf}^+$, we have $v(\af_\bullet) = v(\widetilde{\af}_\bullet)$.
        \item[(iii)] If $\af_\bullet\subseteq \af'_\bullet$, then $e(\af_\bullet)\geq e(\af'_\bullet)$ with equality if and only if $\widetilde{\af}_\bullet = \widetilde{\af'}_\bullet$.
        \item[(iv)] If $v$ is a valuation of positive volume, then $\af_\bullet(v)$ is saturated.
        \item[(v)] The filtration $\widetilde{\af}_\bullet \widehat{R}$ is the saturation of $\af_\bullet \widehat{R}.$
    \end{itemize}
\end{lemma}

Lastly, we state a result which combines \cite[Corollary 11]{bivia-ausina_log_2016} (Rees's theorem for the invariant $\Ec_n$) with \cite[Theorem 1.4]{blum2024convexitymultiplicitiesfiltrationslocal} (Rees's theorem for filtrations).
\begin{lemma}\label{lemma:dp-rees-filt}
    Let $(R, \mf)$ be an excellent regular local $\Q$-algebra. Suppose $\af_\bullet, \af'_\bullet$ are linearly bounded $\mf$-filtrations. If $\af_\bullet\subseteq \af'_\bullet$ then $\Ec_n(\af_\bullet)\leq \Ec_n(\af'_\bullet)$ with equality if and only if $\widetilde{\af_\bullet} = \widetilde{\af'_\bullet}$.
\end{lemma}
\begin{proof}
Assuming $\Ec_n(\af_\bullet) = \Ec_n(\af'_\bullet)$, we have in particular $e_n(\af_\bullet) = e_n(\af'_\bullet)$, so $\widetilde{\af_\bullet}=\widetilde{\af'_\bullet}$. 

Conversely, we suppose $\widetilde{\af_\bullet} = \widetilde{\af'_\bullet}$. We first prove the result in the case that $R$ is complete. The containment $\af_\bullet\subseteq \af'_\bullet$ implies $e_j(\af_\bullet)\geq e_j(\af'_\bullet)$, so \cite[Proposition 10]{bivia-ausina_log_2016} implies $\Ec_n(\af_\bullet)\leq \Ec_n(\af'_\bullet)$ with equality if and only if $e_j(\af_\bullet) = e_j(\af'_\bullet)$ for all $1\leq j\leq n$. Define the filtration $\mf^{\alpha\bullet}$, rescaled from Example \ref{ex:ratl-intl}, by $\mf^{\alpha\lambda}:= \mf^{\ceil{\alpha\lambda}}$. 
    \cite[Proposition 3.9]{blum2024convexitymultiplicitiesfiltrationslocal} implies $v(\af_\bullet) = v(\af'_\bullet)$ for every divisorial valuation with $c_R(v) = \mf$, so we have $v(\af_\bullet \mf^{\alpha\bullet}) = v(\af'_\bullet \mf^{\alpha \bullet})$ for all $\alpha\in \R^+$, hence $e_n(\af_\bullet \mf^{\alpha \bullet}) = e_n(\af'_\bullet \mf^{\alpha\bullet})$ by \cite[Proposition 3.13]{blum2024convexitymultiplicitiesfiltrationslocal}, which is where the completeness hypothesis is used. 
    By \cite[p. 366]{huneke_integral} we have
    \begin{align*}
    e_n(\af_\bullet \mf^{\alpha \bullet}) &= \lim_{\lambda\to\infty} \lambda^{-n}e_n(\af_\lambda \mf^{\alpha\lambda})
    = \lim_{\lambda\to\infty}\lambda^{-n} \sum_{j=0}^n {n\choose j} e(\af_\lambda^{[j]}, (\mf^{\alpha\lambda})^{[n-j]}) 
    \\&= \lim_{\lambda\to\infty}\sum_{j=0}^n 
     {n\choose j}\frac{\ceil{\alpha\lambda}^{n-j}}{\lambda^{n-j}}\frac{e_j(\af_\lambda)}{\lambda^j} = \sum_{j=0}^n {n\choose j} \alpha^{n-j}e_j(\af_\bullet).
    \end{align*}
    The same computation for $e_n(\af'_\bullet \mf^{\alpha\bullet})$ implies $e_j(\af_\bullet) = e_j(\af'_\bullet)$ for all $1\leq j\leq n$.
    
    When $R$ is not necessarily complete, Lemma \ref{lemma:extension-basic} together with the complete case implies
    \[
    \Ec_n(\af_\bullet) = \Ec_n(\af_\bullet \widehat{R}) = \Ec_n(\af_\bullet'\widehat{R}) = \Ec_n(\af'_\bullet).
    \]
\end{proof}

\section{Proof of Demailly--Pham's inequality}\label{sec:3}
Let $v\in \Val_{R, \mf}$ such that $A_R(v)<\infty$. Let $h\in \mf$ be very general and set $\bar{R} = R/(h), \bfr_\bullet(v) = \af_\bullet(v)\cdot \bar{R}$. We prove that 
\[\lct(R, \af_\bullet(v)) \geq \lct(\bar{R}, \bfr_\bullet(v)) + \frac{e_{n-1}(\af_\bullet(v))}{e_n(\af_\bullet(v))}\]
in two steps: first, Lemma \ref{lemma:pham} shows that $\frac{e_{n-1}(\af_\bullet(v))}{e_n(\af_\bullet(v))}=v(\mf)$, and second, Lemma \ref{lemma:loja} shows that 
\(\lct(R, \af_\bullet(v)) \geq \lct(\bar{R}, \bfr_\bullet(v)) + v(h).\)
These two lemmas combine to give an inductive proof of Demailly--Pham's inequality \cite{demailly_sharp_2014}, which we record in Proposition \ref{prop:DP-reproof}.
\begin{lemma}\label{lemma:pham}
    Let $(R, \mf)$ be an excellent regular local $\Q$-algebra such that $R/\mf$ is uncountable and $v\in \mathrm{Val}_{R, \mf}$. If $A_R(v) < \infty$, then $e_n(\af_\bullet(v)) = e_{n-1}(\af_\bullet(v))/v(\mf)$.
\end{lemma}
\begin{proof}
Let $\Gamma$ denote the value semigroup of $v$. Let $h\in \mf\setminus \mf^2$ be very general: in particular, we impose that $v(h) = v(\mf)$ and $e_j(\af_t(v)\cdot R/(h)) = e_j(\af_t(v))$ for all $t\in \Z^+\cup \Gamma$ and all $1\leq j\leq n-1$, which occurs when $\bar{h}\in \mf/\mf^2$ is very general. Set $\gamma:= v(h)$. For $f\in R$, we have 
\[
fh\in \af_{\gamma m}(v) \iff v(fh) \geq \gamma m \iff v(f)\geq \gamma (m-1) \iff f\in \af_{\gamma(m-1)}(v),
\]
so we have an exact sequence
\begin{equation}\label{eq:colon}
0\to \frac{R}{\af_{\gamma(m-1)}(v)}\xrightarrow{\cdot h}\frac{R}{\af_{\gamma m}(v)}\to \frac{R}{(\af_{\gamma m}(v), h)}\to 0.
\end{equation}
Telescoping, we derive the identity
\[
\ell_R\left(\frac{R}{\af_{\gamma m}(v)}\right) = \sum_{i=1}^m \ell_R\left(\frac{R}{(\af_{i\gamma}(v),h)}\right),
\]
which, together with $\ell_R(\frac{R}{\af_{i\gamma}(v) ,h}) = e_{n-1}(\af_\bullet(v))\frac{(i\gamma)^{n-1}}{(n-1)!} + o(i^{n-1})$ implies
\[
e_n(\af_\bullet(v)) = \lim_{m\to\infty} \frac{n!}{(m\gamma)^n}\ell_R\left(\frac{R}{\af_{m\gamma}(v)}\right) = \lim_{m\to\infty} \frac{n}{m\gamma} \sum_{i=1}^m \frac{(n-1)!}{(m\gamma)^{n-1}}\ell_R\left(\frac{R}{(\af_{i\gamma}(v),h)}\right) = \frac{e_{n-1}(\af_\bullet(v))}{\gamma}.
\]
\end{proof}
\begin{lemma}\label{lemma:loja}
Let $(R, \mf)$ be an excellent regular local $\Q$-algebra and $v: R\setminus \{0\}\to \R_{\geq 0}$ a real valuation. For any $h\in \mf\setminus \mf^2$, define $\bfr_\bullet(v)$ as a filtration on $R/(h)$ via $\bfr_\lambda(v) = \af_\lambda(v)\cdot R/(h)$. Then $\lct(\af_\bullet(v)) \geq \lct(\bfr_\bullet(v)) + v(h)$. 
\end{lemma}
\begin{proof}
If $\gamma:=v(h)= 0$, the claim follows from inversion of adjunction (see \cite[\S 3]{sato2022deformationslogterminalsemi} for the excellent local case). Suppose instead $\gamma>0$. Inversion of adjunction implies that for all $\lambda>0$, the pair
\(
(R, \af_\lambda^{\lct(\bfr_\lambda)}\cdot h^1)
\)
is lc. For all $m\in \Z^+$, the containment $h^m\in \af_{m\gamma}$ implies $(R, \af_{m\gamma}^{\lct(\bfr_{m\gamma}(v)) + 1/m})$ is lc, hence
\[
\lct(\af_\bullet) = \lim_{m\to\infty} m\gamma\lct(\af_{m\gamma}) \geq \lim_{m\to\infty} m\gamma(\lct(\bfr_{m\gamma}) + 1/m) = \lct(\bfr_\bullet(v))+\gamma.
\]
\end{proof}
We now give our proof of Demailly--Pham's inequality for linearly bounded filtrations.
\begin{prop}[\cite{demailly_sharp_2014}]\label{prop:DP-reproof}
    Let $(R, \mf)$ be an excellent regular local $\Q$-algebra. Let $J\subseteq \mf$ be an ideal of height $l$ and $\af_\bullet$ a $J$-linearly bounded filtration. Then $\Ec_l(\af_\bullet)\leq \lct(\af_\bullet)$.
\end{prop}
\begin{proof}
    We prove the claim by induction on $n$, with $n = 1$ as the trivial base case. The hypotheses and the quantities $\Ec_l(\af_\bullet), \lct(\af_\bullet)$ are invariant under completion and field extension by Lemma \ref{lemma:extension-basic}, so we may assume $R$ contains an uncountable field. If $\codim(J) = l< n$, then we may choose $h_{l+1},\dots, h_n \in \mf\setminus \mf^2$ very general such that $e_j(\af_t) = e_j(\af_t\cdot R/(h_{l+1},\dots, h_n))$ for all $t\in \Z^+, 1\leq j\leq l$. With $\bar{R}:=  R/(h_{l+1},\dots, h_n)$, we have $\Ec_l(\af_\bullet) = \Ec_l(\af_\bullet \cdot \bar{R})$. Inversion of adjunction of log canonicity \cite[\S 3]{sato2022deformationslogterminalsemi} implies that $\lct(R, \af_\bullet)\geq \lct(\bar{R}, \af_\bullet \cdot \bar{R})$, so it suffices to prove the claim when $\codim(J) = n$, in which case $\af_\bullet$ is a linearly bounded $\mf$-filtration.
    
    We may use Theorem \ref{thm:MJA} to pick $v\in \mathrm{Val}_R$ such that $\lct(\af_\bullet) = A_R(v)/v(\af_\bullet)$. Linear boundedness implies $\lct(\af_\bullet)\in [\lct(\mf^{C_1\bullet}), \lct(\mf^{C_2\bullet})] \subseteq (0, \infty)$, so $v(\af_\bullet)> 0$. As $v(\af_\bullet)> 0$ and $\sqrt{\af_\lambda} = \mf$ for all $\lambda > 0$, we also have $v(\mf)>0$, so we are in the situation of Lemma \ref{lemma:pham}. The quantity $A_R(v)/v(\af_\bullet)$ is invariant under scaling, so we rescale $v$ such that $v(\af_\bullet) = 1$. As $v(\af_\lambda) \geq \lambda v(\af_\bullet) = \lambda$ for all $\lambda \geq 0$, we have $\af_\bullet\subseteq \af_\bullet(v)$. By \cite[Proposition 7.10]{jonsson_valuations_2012}, we also have $\lct(\af_\bullet) = \lct(\af_\bullet(v))$. Next, let $h\in \mf\setminus \mf^2, \bfr_\bullet(v)$ on $R/(h)$ be  as in the proof of Lemma \ref{lemma:pham}. Applying Lemmas \ref{lemma:loja} and \ref{lemma:pham}, we compute
    \[
    \lct(R,\af_\bullet) = \lct(R, \af_\bullet(v)) \geq \lct(R/(h), \bfr_\bullet(v)) + \frac{e_{n-1}(\af_\bullet(v))}{e_n(\af_\bullet(v))}.
    \]
    Using the inductive hypothesis, we deduce that
    \[
    \lct(R/(h), \bfr_\bullet(v)) + \frac{e_{n-1}(\af_\bullet(v))}{e_n(\af_\bullet(v))} \geq \Ec_{n-1}(\bfr_\bullet(v)) + \frac{e_{n-1}(\af_\bullet(v))}{e_n(\af_\bullet(v))} = \Ec_n(\af_\bullet(v)).
    \]
    Finally, as $\af_\bullet\subseteq \af_\bullet(v)$, we conclude the claimed inequality $\Ec_n(\af_\bullet) \leq \Ec_n(\af_\bullet(v))\leq \lct(\af_\bullet)$.
\end{proof}
\section{The numerical characterization}\label{sec:4}
Throughout this section, we fix $k$ an \textit{uncountable} algebraically closed field of characteristic zero.
\subsection{Statements and reductions}
We state a special case of the theorem which contains most of the difficulty. The most general version is deferred to Section \ref{sec:5}. 
\begin{theorem}\label{thm:MAIN}
    Let $(R, \mf) = (\Oc_{X,\xi}, \mf_\xi)$ be the local ring of a smooth $k$-variety at a closed point. Let $v\in \mathrm{Val}_R$ be a quasi-monomial valuation and suppose that $v$ is centered on $\mf$. Then, with $n=\dim R$,  we have $\Ec_n(\af_\bullet(v)) = A_R(v)$ if and only if $v$ is a monomial valuation. 
\end{theorem}
The fact that monomial valuations satisfy $\Ec_n(\af_\bullet(v)) = A_R(v)$ is Example \ref{example:monomial-is-sharp}; this section is dedicated to the more difficult proof of the reverse implication. We prove Theorem \ref{thm:MAIN} by induction on $\dim R$. The exact statement needed for the induction is a version for $\mf$-filtrations; we prove the theorem via the chain of implications
\[
\dots \implies \mathrm{Thm}\ 4.1\ (\dim n-1)\overbrace{\implies}^{\text{Lemma \ref{lemma:cor-filt-QM}}} \mathrm{Cor}\ 4.2\ (\dim n-1)\overbrace{\implies}^{\bigstar} \mathrm{Thm}\ 4.1\ (\dim n)\implies \dots.
\]
The base case when $n = 1$ is straightforward: every valuation on a DVR is a scalar  multiple of the order valuation, which is monomial.
\begin{corollary}\label{cor:MAIN-filtration}
	Let $(R, \mf)$ be as in Theorem \ref{thm:MAIN}. Let $\af_\bullet\subseteq R$ be a linearly bounded $\mf$-filtration which satisfies $\Ec_n(\af_\bullet) = \lct(\af_\bullet)$. Then there exists a monomial valuation $v\in \mathrm{Val}_{R,\mf}$ such that $\widetilde{\af}_\bullet = \af_\bullet(v)$.
\end{corollary}
\begin{lemma}\label{lemma:cor-filt-QM}
	If Theorem \ref{thm:MAIN} holds in dimension $n$, then so does Corollary \ref{cor:MAIN-filtration}.
\end{lemma}
\begin{proof}
By \cite[Theorem 1.1]{xu2019minimizingvaluationquasimonomial}, there exists a quasi-monomial valuation $v\in \mathrm{Val}_{R,\mf}$ such that $A_R(v)/v(\af_\bullet) = \lct(\af_\bullet)$. Without loss of generality, rescale $v$ so that $v(\af_\bullet) = 1$. We then have $\af_\bullet\subseteq \af_\bullet(v)$ and $A_R(v) = \lct(\af_\bullet)$, which by Proposition \ref{prop:DP-reproof} implies
	\[
	\Ec_n(\af_\bullet) \leq \Ec_n(\af_\bullet(v)) \leq A_R(v) = \lct(\af_\bullet) = \Ec_n(\af_\bullet),
	\]
	so $\Ec_n(\af_\bullet) = \Ec_n(\af_\bullet(v))$ and $\Ec_n(\af_\bullet(v)) = A_R(v)$. We first deduce by Lemma \ref{lemma:dp-rees-filt} that $\widetilde{\af}_\bullet = \widetilde{\af}_\bullet(v) = \af_\bullet(v)$. Second, the assumption that Theorem \ref{thm:MAIN} holds for $R$ implies that $v$ is a monomial valuation, proving the claim.
\end{proof}
Using a similar idea, we also deduce Corollary \hyperref[cor:intro-ideals]{A}.
\begin{proof}[Proof of Corollary A]
    Let $(R, \mf)$ be the local ring of a smooth complex variety at a closed point, and set $n:=\dim R$. Let $I\subseteq R$ be an $\mf$-primary ideal and suppose $\Ec_n(I) = \lct(I)$. Let $v$ be a divisorial valuation computing $\lct(I)$: that is, $v(I) = 1$ and $A_R(v) = \lct(I)$. Then we have
    \[
    \Ec_n(I) \leq \Ec_n(\af_\bullet(v))\leq A_R(v) = \Ec_n(I),
    \]
    so $v$ is a monomial valuation by Theorem \ref{thm:MAIN}. We also compute
    \[
    \Ec_n(I) \leq \Ec_n(\af_1(v)) \leq \Ec_n(\af_\bullet(v)),
    \]
    so $\overline{I} = \overline{\af_1}$ by 
    Rees's theorem for $\Ec_n$ \cite[Corollary 11]{bivia-ausina_log_2016}. If $v\in \mathrm{QM}(R, \mathrm{div}(x_1\dots x_n))$, then $\bar{I}$ is in particular a monomial ideal in the coordinates $x_1,\dots, x_n$ which satisfies $\Ec_n(\bar{I}) = \lct(\bar{I})$. We conclude that $\bar{I} = \overline{(x_1^{d_1},\dots, x_n^{d_n})}$ by \cite{rashkovskii_extremal_2015}.
\end{proof}
We recall the proof outline from the introduction: let $h\in \mf$ such that $\bar{h}\in \mf/\mf^2$ is very general and set $\bar{R}:= R/(h)$. Form the filtration $\af_\bullet(v)$ on $R$ and the filtration $\bfr_\bullet(v) = \af_\bullet(v)\cdot \bar{R}$. When $A_R(v) = \Ec_n(\af_\bullet(v))$, the identity $\Ec_n(\af_\bullet(v)) = \Ec_{n-1}(\bfr_\bullet(v)) + \frac{e_{n-1}(\af_\bullet(v))}{e_n(\af_\bullet(v))}$ implies the two inductive inputs In$_1$ and In$_2$: 
\[
(\text{In}_1): A_X(v) - \lct(\bar{R}, \bfr_\bullet(v)) = \frac{e_{n-1}(\af_\bullet(v))}{e_n(\af_\bullet(v))}\qquad\qquad (\text{In}_2):\lct(\bar{R}, \bfr_\bullet(v)) = \Ec_{n-1}(\bfr_\bullet(v)).
\]
In$_2$ implies that $\bfr_\bullet(v)$ is the filtration associated to a monomial valuation on $\bar{R}$ \textit{up to saturation}; this is Lemma \ref{lemma:cor-filt-QM}. We will prove the harder step $\bigstar$ over the next two subsections. We use In$_1$ to show that $\bfr_\bullet(v)$ is saturated, first in the divisorial case (subsection \ref{sec:4.2}) and then in the quasi-monomial case (subsection \ref{sec:4.3}). Once we've shown that $\bfr_\bullet(v)$ is the filtration associated to a monomial valuation on $\bar{R}$, we deduce that $v$ is a monomial valuation from a monomial lifting lemma that we prove below.

\begin{lemma}\label{lemma:lifting-monomials}
    Let $(R, \mf)$ be an excellent regular local $\Q$-algebra and $v\in \mathrm{Val}_R$ a valuation. Let $h\in \mf\setminus \mf^2$ with $v(h)=v(\mf)$, set $\bar{R} = R/(h)$, and $\bfr_\bullet(v)$ the expansion of $\af_\bullet(v)$ to $\bar{R}$. If there exists a monomial valuation $w\in \mathrm{Val}_{\bar R}$ such that $\bfr_\bullet(v) = \af_\bullet(w)$, then $v$ is a monomial valuation.
\end{lemma}
\begin{proof}
Suppose that $z_1,\dots, z_{n-1}$ is a regular system of parameters for $\bar{R}$ such that, for some $1\leq r\leq n-1$, we have $w = \val_{(z_1,\dots, z_r), (a_1,\dots, a_r)} \in \mathrm{QM}(\bar{R}, \mathrm{div}(z_1\dots z_r))$. 

Suppose first $v(h)>0$. Then $v(\mf) = v(h) > 0$, so $\af_\bullet(v)$ is an $\mf$-filtration, hence $c_{\bar{R}}(w) = \mf/(h)$ and thus $r = n-1$. Set $a_n = v(h)$ and $\ab = (a_1,\dots, a_n)$. For $1\leq i\leq n-1$ we have $z_i\in \bfr_{a_i}(v)$, so there exists a lift $\tilde{z}_i\in \af_{a_i}(v)$ of $z_i$ mod $h$. We define $\tilde{w}$ as the monomial valuation on $R$ associated to the coordinates $\tilde{z}_1,\dots, \tilde{z}_{n-1}, h$ and the weight vector $\ab$.

On the one hand, we have $\af_\bullet(\tilde{w}) \subseteq \af_\bullet(v)$. On the other hand, $\af_\bullet(\tilde{w})$ and $\af_\bullet(v)$ have the same restriction mod $h$. The exact sequence \eqref{eq:colon} implies that 
\[
\af_\lambda(v) = \af_\lambda(\tilde{w}) + h\af_{\lambda - a_n}(v).
\]
Telescoping, we obtain
\[
\af_\lambda(v) = \sum_{j=0}^{\ceil{\lambda/a_n}} h^j \af_{\lambda-j a_n}(\tilde{w}) = \af_\lambda(\tilde{w}).
\]
In the other case, suppose $v(h) = 0$. Define $\tilde{w}$ by lifting $z_i$ to $\tilde{z_i}\in \af_{a_i}(v)$ for $1\leq i\leq r$, lifting $z_j$ to $\tilde{z}_j\in \mf$ mod $h$ for $r+1\leq j\leq n-1$, and setting $\tilde{z}_n = h$. Using the weight vector $(a_1,\dots, a_r, 0, \dots, 0)$, we again have $\af_\lambda(v) = \af_\lambda(\tilde{w})+h\af_\lambda(v)$, which implies $\af_\lambda(v) = \af_\lambda(\tilde{w})$ by Nakayama's lemma.
\end{proof}

\subsection{Consequences of the first inductive input \texorpdfstring{\eqref{eqn:I1}}{I1} for divisorial valuations}\label{sec:4.2}
In this subsection, we assume the first inductive input holds and that $\lct(\af_\bullet(v)) = A_X(v)$ and conclude that the quotient filtration $\bfr_\bullet(v)$ is saturated. This step is the key idea in this paper.
\begin{notation}\label{note:divisorial-setup}
    We suppose that 
    \begin{itemize}
        \item $X$ is a smooth $k$-variety and $\xi\in X$ a \textit{closed} point;
        \item $(R, \mf) = (\Oc_{X,\xi}, \mf_\xi)$ is the local ring at $\xi$ and $n:=\dim R \geq 2$;
        \item $v = \ord_E$ is a divisorial valuation centered on $\mf$;
        \item $\af_\bullet(v)$ is the $\Z$-graded sequence of ideals given by $\af_m = \{f\in R:v(f)\geq m\}$;
        \item $h\in \mf$ such that $\bar{h}\in \mf/\mf^2$ is very general;
        \item $\bar{R}$ denotes $R/(h)$ and $\bfr_\bullet(v)$ denotes the expansion of $\af_\bullet(v)$ to $\bar R$.
    \end{itemize}
    After shrinking $X$ to an affine neighborhood of $\xi$, we may assume that $X = \Spec A$, $H = V(h)$ is smooth and connected, and $\omega_X = \Oc_X$. This does not change any of the invariants under consideration, which are always local.
\end{notation}

We construct a birational model $Y\to X$ which is an isomorphism away from $\xi$ and which supports a divisor $E_Y$ with $\ord_{E_Y} = v$ (Lemma \ref{lemma:divisorial-setup} (i)-(ii)). Letting $H_Y$ denote the strict transform of $\mathrm{div}(h)$ on $Y$, a short calculation (Lemma \ref{lemma:divisorial-setup} (iii)-(vi) together with In$_1$) shows that $(Y, H_Y+E_Y)$ is lc. From there, we study a multigraded section algebra $\Ac$ associated to $H_Y+E_Y$ and $-E_Y$ as in \cite{chen2025finitegenerationhigherrank}. The associated graded ring $\gr_{\bfr_\bullet(v)}\bar{R}:=\bigoplus_{m\geq 0} \frac{\bfr_m
(v)}{\bfr_{m+1}(v)}$ embeds into a quotient of $\Ac$, which we show is reduced using \cite[Theorem 3.5]{chen2025finitegenerationhigherrank}. From reducedness of $\gr_{\bfr_\bullet(v)}\bar{R}$, we deduce that $\bfr_\bullet(v)$ is saturated. 
\begin{lemma}\label{lemma:divisorial-setup}
    Assume the setting of Notation \ref{note:divisorial-setup}. Suppose that $A_R(v) - 1< \lct(\af_\bullet(v))$. Then there exists a proper birational map $\pi: Y\to X$ such that:
    \begin{enumerate}[(i)]
        \item $Y$ is klt;
        \item there is a prime divisor $E_Y\subseteq Y$, which is the unique exceptional divisor of $\pi$, such that $-E_Y$ is $\pi$-ample and $\ord_{E_Y} = v$;
    \end{enumerate}
    If $H_Y:=\pi^{-1}_*(\mathrm{div(h))}$ denotes the strict transform of $\mathrm{div}(h)$ on $Y$, then 
    \begin{itemize}
        \item[(iii)] $H_Y$ is prime and $\Q$-Cartier;
        \item[(iv)] $-K_Y-H_Y-E_Y$ is $\pi$-ample;
        \item[(v)] The pair $(Y, H_Y)$ is lc if and only if $1 +v(h) + \lct(\bfr_\bullet) - A_R(v) \geq 0$;
        \item[(vi)] If $1 +v(h) + \lct(\bfr_\bullet) - A_R(v)\geq 0$, then this quantity coincides with $\lct(Y, H_Y; E_Y)$.
    \end{itemize}
\end{lemma}
\begin{proof}
    We define $\af'_\bullet\subseteq A$ by setting $\af'_m(v) = \af_m(v)\cap A$. Then $\af'_\bullet(v)$ is the unit ideal away from $\xi$, so $\lct(\af'_\bullet(v)) = \lct(\af_\bullet)$. Letting $Y$ denote the relative Proj $\rProj_X(\bigoplus_{m\geq 0}\af'_m(v))$, \cite[Theorem 1.4 and Proposition 1.5]{blum_divisors_2021} implies finite generation of $\af_\bullet$ together with properties (i) and (ii). 

The strict transform of a prime divisor is again prime, and $H_Y = \pi^*\mathrm{div(h)} - v(h)E_Y$ realizes $H_Y$ as a difference of $\Q$-Cartier divisors, proving (iii). As $E_Y$ is the unique exceptional divisor of $\pi$, we have $K_Y\sim_{\Q} \pi^*K_X + (A_R(v)-1)E_Y$.  This lets us compute
    \[
    K_Y + E_Y + H_Y = \pi^*(K_X + \mathrm{div}(h)) + (A_R(v)-v(h))E_Y \sim_{\Q} (A_R(v) - v(h))E_Y.
    \]
    Applying Demailly--Pham's inequality and Lemma \ref{lemma:pham}, we deduce
    \[
    A_R(v) \geq \lct(\af_\bullet(v)) \geq \Ec_n(\af_\bullet(v)) > \frac{e_{n-1}(\af_\bullet(v))}{e_n(\af_\bullet(v))} = v(h),
    \]
    so $(A_R(v) - v(h))> 0$. $\pi$-ampleness of $-E_Y$ implies (iv).

For (v)-(vi), we note that the pair $(X, \mathrm{div}(h) + \af_\bullet(v)^\lambda)$ is lc if and only if $(Y, H_Y - K_{Y/X} +(v(h) + \lambda)E_Y)$ is.  It follows that
    \begin{align*}
    \lct(Y,H_Y;E_Y) &= \sup\{\lambda: (Y, H_Y+\lambda E_Y) \text{ lc}\} \\&= \sup\{v(h) + (1 - A_R(v)) + \lambda: (X, H+\af_\bullet(v)^\lambda) \text{ lc}\} \\&= 1 + v(h) + \lct(\bfr_\bullet(v)) - A_R(v),
    \end{align*}
    proving both claims.
\end{proof}
\begin{lemma}\label{lemma:saturation}
    Assume the setting of Notation \ref{note:divisorial-setup} and Lemma \ref{lemma:divisorial-setup}. If the pair $(Y, H_Y+E_Y)$ is lc, then the graded sequence $\bfr_\bullet(v)$, when considered as a filtration by setting $\bfr_\lambda(v):= \bfr_{\ceil{\lambda}}(v)$, is saturated.
\end{lemma}
\begin{proof}
We study the multigraded extended Rees algebra as in \cite{chen2025finitegenerationhigherrank} associated to the lc pair $(Y, H_Y+E_Y)$ and the $\Q$-Cartier $\Z$-divisor $-E_Y$. For an integer $p\in \Z$, set $p_+:= \max(p, 0)$. We define 
\[
\Ac:= \bigoplus_{m\geq 0} \bigoplus_{(a,b)\in \Z^2} H^0(Y, \Oc_Y(-mE_Y - a_+E_Y - b_+H_Y))u^mt_1^{-a}t_2^{-b}.
\]
As $Y$ is klt, the lc centers of $(Y, H_Y+E_Y)$ are contained in the support of $H_Y+E_Y$. The remaining conclusions of Lemma \ref{lemma:divisorial-setup} imply that Chen's hypotheses are satisfied, so \cite[Theorem 3.5 (3)]{chen2025finitegenerationhigherrank} implies that $\Ac/(t_1, t_2)\Ac$ embeds into $ K(E_Y\cap H_Y)[u^{\pm 1}, t_1^{\pm 1}, t_2^{\pm 1}]$. The subscheme $E_Y\cap H_Y$ is reduced by Lemma 2.14 in op. cit., so $\Ac/(t_1, t_2)\Ac$ itself is reduced.

To prove the lemma, we will show that $\gr_{\bfr_\bullet(v)}(\bar{R})$ is a subring of $\Ac/(t_1,t_2)\Ac$. To see this, we have
   \begin{align*}
    &\left(\frac{\Ac}{(t_1,t_2)\Ac}\right)_{(m,0,0)} \\=& \frac{H^0(Y, \Oc_Y(-mE_Y))}{H^0(Y, \Oc_Y((-m-1)E_Y)) + H^0(Y, \Oc_Y(-mE_Y-H_Y))}
   \\=&\frac{H^0(X, \pi_*\Oc_Y(-mE_Y))}{H^0(X,\pi_*\Oc_Y((-m-1)E_Y)) + H^0(X, \pi_*(\Oc_Y(-(m-v(h))E_Y)\otimes_{\Oc_Y} \pi^*(h\cdot \Oc_X)))}
   \\=& \frac{\af'_m(v)}{\af'_{m+1}(v) +H^0(X, \pi_*(\Oc_Y(-(m-v(h))E_Y))\otimes_{\Oc_X}h\Oc_X)}=\frac{\af'_m(v)}{\af'_{m+1}(v) + h\af'_{m-v(h)}(v)}.
   \end{align*}
    The modules $\frac{\af'_m(v)}{\af'_{m+1}(v)}$ are supported only at $\mf_\xi$ and so are not affected by localization. For each $m\geq 0$, the fact that $h\af_{m-v(h)}(v) = (h)\cap \af_m(v)$
    identifies $\left(\frac{\Ac}{(t_1,t_2)\Ac}\right)_{(m,0,0)}$ with $\frac{\af_m}{\af_{m+1}(v)+ (h)\cap \af_m(v)}=\frac{\bfr_m}{\bfr_{m+1}}$, so we obtain an embedding
   \[
   \gr_{\bfr_\bullet(v)}\bar{R} = \bigoplus_{m\geq 0} \frac{\bfr_m(v)}{\bfr_{m+1}(v)} = \bigoplus_{m\geq 0} \left(\frac{\Ac}{(t_1,t_2)\Ac}\right)_{(m,0,0)} \hookrightarrow \frac{\Ac}{(t_1,t_2)\Ac}.
   \]
   We proceed to a proof that $\bfr_\bullet(v)$ is saturated. Recall from the proof of Lemma \ref{lemma:divisorial-setup} that $\af_\bullet(v)$, and hence $\bfr_\bullet(v)$, is finitely generated; choose $s\in \Z^+$ such that $\bfr_{st}(v) = \bfr_s^t(v)$ for all $t\in \Z^+$. Let $v_1,\dots, v_r$ be the Rees valuations of $\bfr_s(v)$ and compute 
   \begin{equation}\label{eq:valuation_of_b}
   v_i(\bfr_\bullet(v)) = \lim_{m\to\infty} \frac{v_i(\bfr_m(v))}{m} = \lim_{m\to\infty} \frac{v_i(\bfr_{ms}(v))}{ms} = \frac{v_i(\bfr_s(v))}{s}.
   \end{equation}
   Suppose that there exists $\lambda>0$ and $f\in \widetilde{\bfr}_\lambda(v)\setminus \bfr_\lambda(v)$. Let $\mu\in \Z_{\geq 0}$ be maximal such that $f\in \bfr_\mu(v)$. By \eqref{eq:valuation_of_b}, for each Rees valuation $v_i$ we have $v_i(f)\geq \lambda v_i(\bfr_\bullet(v)) = \frac{\lambda}{s}v_i(\bfr_s(v))$. Consequently, for each $m\geq n$, Brian\c{c}on--Skoda \cite[Corollary 13.3.4]{huneke_integral} implies that $f^{\ceil{sm/\lambda}}\in \overline{\bfr_s^m(v)}\subseteq \bfr_s^{m+2-n}(v)$. 

   As $\mu < \lambda$, we may choose $m\gg 0$ such that $\mu \ceil{sm/\lambda} < s(m+2-n)$. With this choice of $m$, we have
   \[f\in \bfr_\mu(v) \setminus \bfr_{\mu+1}(v), f^{\ceil{sm/\lambda}}\in \bfr_{s(m+2-n)}(v)\subseteq\bfr_{\mu\ceil{sm/\lambda}+1}(v).\] But then the initial form $\ini(f) \in \frac{\bfr_\mu(v)}{\bfr_{\mu+1}(v)}$ is nilpotent, contradicting reducedness of $\gr_{\bfr_\bullet(v)}\bar{R}$.
\end{proof}

\subsection{Consequences of \texorpdfstring{\eqref{eqn:I1}, \eqref{eqn:I2}}{(I1), (I2)} for quasi-monomial valuations}\label{sec:4.3}
Using the results of the previous subsection, we prove the step $\bigstar$ and deduce Theorem \ref{thm:MAIN}, drawing on a strategy appearing in \cite{li2019stabilityvaluationshigherrational,blum2019uniquenesskpolystabledegenerationsfano,liu2022finitegenerationvaluationscomputing}. We approximate a given quasi-monomial valuation $v$ by a fast-converging sequence of divisorial valuations $v_{\ab^{(j)}}$. Associated to each divisorial valuation we construct a birational model $Y^{(j)}\to X$ and an auxiliary pair $(Y^{(j)}, H_{Y^{(j)}}; E_{Y^{(j)}})$. Fast convergence of $v_{\ab^{(j)}}\to v$ shows that $\lct(Y^{(j)}, H_{Y^{(j)}}; E_{Y^{(j)}}) \to 1$ as $j\to \infty$, which implies that the pair $(Y^{(j)}, H_{Y^{(j)}}+ E_{Y^{(j)}})$ is lc for large enough $j$ by ACC for lc thresholds \cite{hacon2012acclogcanonicalthresholds}. The results of subsection \ref{sec:4.2} imply that the filtrations $\bfr_\bullet(v_{\ab^{(j)}})$ are saturated, which we push through the limit $v_{\ab^{(j)}}\to v$. From there, we deduce that $\bfr_\bullet(v)$ is the filtration associated to a monomial valuation; monomial lifting (Lemma \ref{lemma:lifting-monomials})  implies that $v$ is a monomial valuation.
\begin{proof}[Proof of Theorem 4.1]
We retain the assumptions of the previous two subsections:
\begin{itemize}
	\item $X = \Spec A$ is a smooth affine $k$-variety with $\omega_X = \Oc_X$;
	\item $\xi\in X$  is a closed point; 
	\item $(R, \mf) = (\Oc_{X,\xi}, \mf_\xi)$ and $n:=\dim R$;
	\item $(W, D)$ is a log-smooth model of $\Spec R$ and $v\in \mathrm{QM}^+_\eta(W,D)$;
	\item We assume that $\Ec_n(\af_\bullet(v)) = A_R(v)$.
\end{itemize}
	Suppose $D = \mathrm{div}(y_1\dots y_r)$ near $\eta$ and let $v = \val_{\yb, \ab^{(*)}}$. Without loss of generality, we may rescale $v$ so that the $a_i^{(*)}$ are irrational. We may then take a \textbf{simultaneous Dirichlet approximation} to $\ab^{(*)}$; that is, we choose a sequence of rational vectors 
    \[\bigg\{\ab^{(j)}:=\left(\frac{p_1^{(j)}}{q^{(j)}},\dots, \frac{p_r^{(j)}}{q^{(j)}}\right)\bigg\}_{j\in \Z^+}\subseteq \Q_{>0}^r\]
    such that $q^{(j)}\to \infty$ and $|a_i^{(*)} - a_i^{(j)}| < (q^{(j)})^{-1-1/r}$ for all $j$.
    
    For two vectors $\ab, \ab'\in \R^r_{>0}$, define $\rho = \rho(\ab, \ab')$ by
    \[\rho:= \max\left\{\frac{a_1}{a'_1}, \frac{a'_1}{a_1},\dots, \frac{a'_r}{a_r}\right\}.
    \]
    Define $v_{\ab}:=\val_{\yb, \ab}$. With our $\rho$, we have
    \begin{equation}\label{eq:double-izumi}
    \af_{\rho\bullet}(v_\ab) \subseteq \af_\bullet(v_{\ab'})\subseteq \af_{\rho^{-1}\bullet}(v_\ab) \implies \rho^{-1}\Ec_n(\af_\bullet(v_\ab))\leq \Ec_n(\af_\bullet(v_{\ab'}))\leq \rho \Ec_n(\af_\bullet(v_\ab)),
    \end{equation}
   implying that $\ab\mapsto \Ec_n(\af_\bullet(v_{\ab}))$ is locally Lipschitz continuous on $\R^r_{>0}$. Combined with the computation $A_R(v_{\ab}) = a_1A_R(\ord_{D_1}) + \dots + a_rA_R(\ord_{D_r})$ of Theorem \ref{thm:disc-prop}, there exist auxiliary constants $C_1,C_2$, a constant $C$ and a neighborhood $\ab^{(*)} \in U\subseteq \R^r_{>0}$ such that, for all $\ab\in U$, we have
   \begin{equation}\label{eqn:lipschitz}
    \begin{aligned}
&A_R(v_{\ab}) - \Ec_n(\af_\bullet(v_{\ab})) 
\\&= (A_R(v_{\ab}) - A_R(v_{\ab^{(*)}})) - (\Ec_n(\af_\bullet(v_{\ab})) -  \Ec_n(\af_\bullet(v_{\ab^{(*)}})))
+ (A_R(v_{\ab^{(*)}}) - \Ec_n(\af_\bullet(v_{\ab^{(*)}})))\\
&\leq |A_R(v_{\ab}) - A_R(v_{\ab^{(*)}})| + |\Ec_n(\af_\bullet(v_{\ab})) -  \Ec_n(\af_\bullet(v_{\ab^{(*)}}))| \leq (C_1 + C_2)|\ab - \ab^{(*)}| =: C|\ab-\ab^{(*)}|.
    \end{aligned}
    \end{equation}
    In the previous line, we use that $A_R(v_{\ab^{(*)}}) = \Ec_n(\af_\bullet(v_{\ab^{(*)}}))$. The estimate \eqref{eqn:lipschitz} has two important consequences for us. To derive them, we set $d^{(j)}:= \gcd(p_1^{(j)},\dots, p_r^{(j)})$. By \cite[Remark 3.9]{jonsson_valuations_2012}, there exists a prime divisor $E^{(j)}$ on a birational model of $\Spec R$ such that $v_{\ab^{(j)}}$ is a scalar multiple of $\ord_{E^{(j)}}$. To determine the scalar, we observe that the value group of $\ord_{E^{(j)}}$ is $\Z$ and the value group of $v_{\ab^{(j)}}$ is $\frac{d^{(j)}}{q^{(j)}}\Z$, so $w^{(j)}:= \ord_{E^{(j)}} = v_{q^{(j)}\ab^{(j)}/d^{(j)}}$.
    
    We now assume the setting of Notation \ref{note:divisorial-setup} for each $w^{(j)}$:
    \begin{itemize}
    	\item $X$ is a smooth affine $k$-variety and $\xi$ a closed point;
    	\item $(R, \mf) = (\Oc_{X,\xi}, \mf_\xi)$ is the local ring at $\xi$ and $n = \dim R\geq 2$;
    	\item $w^{(j)} = \ord_{E^{(j)}}$ is a divisorial valuation centered on $\mf$;
    	\item $\af_\bullet(w^{(j)})$ is the graded sequence of ideals given by $\af_m = \{f\in R: w^{(j)}(f)\geq m\}$;
    	\item $h\in \mf$ such that $\bar{h} \in \mf/\mf^2$ is very general (we can choose the same $h$ for $v$ and all $w^{(j)}$);
    	\item $\bar{R}$ denotes $R/(h)$ and $\bfr_\bullet(w^{(j)})$ denotes the expansion of $\af_\bullet(w^{(j)})$ to $\bar{R}$.
    	 \end{itemize}
   To see that the hypotheses of Lemma \ref{lemma:divisorial-setup} apply in this case, we let $j \gg 0$ such that $(q^{(j)})^{1/r} > C$ and compute
       \begin{equation}\label{eqn:finite-generation}
    \begin{aligned}
    A_R(w^{(j)}) - 1 &= \frac{q^{(j)}}{d^{(j)}}A_R(v_{\ab^{(j)}}) - 1 \\&\leq \frac{q^{(j)}}{d^{(j)}} (\Ec_n(\af_\bullet(v_{\ab^{(j)}})) + C(q^{(j)})^{-1-1/r}) - 1
    \\&\leq\frac{q^{(j)}}{d^{(j)}}(\lct(\af_\bullet(v_{\ab^{(j)}})) + C(q^{(j)})^{-1-1/r}) - 1
    \\&= \lct(\af_\bullet(w^{(j)})) + \frac{C}{d^{(j)}}(q^{(j)})^{-1/r} - 1 < \lct(\af_\bullet(w^{(j)})).
    \end{aligned}
    \end{equation}
    We may therefore assume the notation of Lemma \ref{lemma:divisorial-setup} as well:
    \begin{itemize}
    	\item $\pi^{(j)}: Y^{(j)}\to X$ is the relative Proj;
    	\item $E_Y^{(j)}$ is the unique exceptional divisor of $\pi^{(j)}$ which satisfies $\ord_{E_Y^{(j)}}=w^{(j)}$;
    	\item $H_Y^{(j)}$ is the strict transform of $\mathrm{div}(h)$ on $Y^{(j)}$.
    \end{itemize}
    The first consequence of \eqref{eqn:lipschitz} was \eqref{eqn:finite-generation}. For the second, we consider the quantity
    \begin{equation}\label{eqn:beta_j}
    1 + w^{(j)}(h) + \lct(\bfr_\bullet(w^{(j)})) - A_R(w^{(j)})
    \end{equation}
   	and compute
    \begin{align*}
    &A_R(w^{(j)}) - w^{(j)}(h)  - \lct(\bfr_\bullet(w^{(j)}))\\
    &\leq A_R(w^{(j)}) - w^{(j)}(h)  - \Ec_{n-1}(\bfr_\bullet(w^{(j)}))\\
    &= A_R(w^{(j)}) - \Ec_n(\af_\bullet(w^{(j)}))\\
    & = \frac{q^{(j)}}{d^{(j)}}(A_R(v_{\ab^{(j)}}) - \Ec_n(\af_\bullet(v_{\ab^{(j)}})))\\
    & \leq Cq^{(j)}|\ab^{(j)} - \ab^{(*)}|\leq C(q^{(j)})^{-1/r},
    \end{align*}
   which means that the quantity \eqref{eqn:beta_j} is positive for $j\gg 0$. Consequently, the pair $(Y^{(j)}, H_Y^{(j)})$ is lc and
   \[
   \lct(Y^{(j)}, H_Y^{(j)}; E_Y^{(j)}) \geq 1 - C(q^{(j)})^{-1/r}.
   \]
   By ACC for lct \cite[Theorem 1.1]{hacon2012acclogcanonicalthresholds} with $I = J = \{1\}$, there exists some $j_0\in \Z^+$ such that $(Y^{(j)}, H_Y^{(j)} + E_Y^{(j)})$ is lc for all $j\geq j_0$. We conclude by Lemma \ref{lemma:saturation} that $\bfr_\bullet(w^{(j)})$ is saturated for all $j\gg 0$.
   
   Set $\rho^{(j)}:=\rho(\ab^{(*)}, \ab^{(j)})$ so that $v\leq \rho^{(j)} v_{\ab^{(j)}}\leq (\rho^{(j)})^2 v$. In this notation, we have $\rho^{(j)}\to 1$ from above and
    \[\af_\lambda(v)\subseteq \af_{\lambda/\rho^{(j)}}(v_{\ab^{(j)}})\subseteq \af_{\lambda/(\rho^{(j)})^2}(v)\]
    and the same containments for the $\bfr_\bullet$. Saturation commutes with rescaling the filtration by \cite[Proposition 3.9]{blum2024convexitymultiplicitiesfiltrationslocal}, so for each $\lambda>0$ we have
    \[
    \widetilde{\bfr}_\lambda(v) \subseteq \widetilde{\bfr}_{\lambda/\rho^{(j)}}(v_{\ab^{(j)}}) = \bfr_{\lambda/\rho^{(j)}}(v_{\ab^{(j)}}) \subseteq \bfr_{\lambda/(\rho^{(j)})^2}(v).
    \]
    Taking $j\to\infty$, left-continuity of $\bfr_\bullet(v)$ implies that $\widetilde{\bfr}_\lambda(v)\subseteq \bfr_\lambda(v)$. The reverse containment is automatic, so $\bfr_\bullet(v) =\widetilde{\bfr}_\bullet(v)$.
   
   We now introduce the second inductive input \eqref{eqn:I2}. The proof of Proposition \ref{prop:DP-reproof} implies that $\Ec_{n-1}(\bfr_\bullet(v)) = \lct(\bfr_\bullet(v))$. The filtration $\bfr_\bullet(v)$ on $\bar{R}$ satisfies the hypotheses of Corollary \ref{cor:MAIN-filtration} in dimension $n-1$, so $\widetilde{\bfr}_\bullet(v)$ is the filtration associated to a monomial valuation by Lemma \ref{lemma:cor-filt-QM}. Together with the fact that $\bfr_\bullet(v)$ is saturated, we conclude that $\bfr_\bullet(v)$ is the filtration associated to a monomial valuation. Finally, Lemma \ref{lemma:lifting-monomials} implies that $v$ is a monomial valuation.    \end{proof}

   From Theorem \ref{thm:MAIN}, we can deduce Theorem \hyperref[thm:intro-val]{B} from the introduction.
   \begin{proof}[Proof of Theorem B]
       Let $v$ be a valuation with $\Ec_n(\af_\bullet(v)) = \lct(\af_\bullet(v)) < \infty$ (which in particular occurs when $\Ec_n(\af_\bullet(v)) = A_X(v) < \infty$). As $\lct(\af_\bullet(v)) \geq \frac{1}{\ord_\mf(\af_\bullet(v))}$ by \cite{skoda_psh_1972}, the filtration $\af_\bullet(v)$ is linearly bounded.
       
       By \cite[Theorem 1.1]{xu2019minimizingvaluationquasimonomial}, there exists a quasi-monomial valuation $w$ computing $\lct(\af_\bullet(v))$ and normalized so that $w(\af_\bullet(v)) = 1$. We then have
       \[
       \Ec_n(\af_\bullet(v)) \leq \Ec_n(\af_\bullet(w)) \leq A_X(w) = \lct(\af_\bullet(v)) = \Ec_n(\af_\bullet(v)).
       \]
       Then $\Ec_n(\af_\bullet(w)) = A_X(w)$, so $w$ is a monomial valuation by Theorem \ref{thm:MAIN}. Moreover, we have $\af_\bullet(v)\subseteq \af_\bullet(w)$ and $\Ec_n(\af_\bullet(v)) = \Ec_n(\af_\bullet(w))$. By Lemma \ref{lemma:dp-rees-filt}, we conclude $v = w$.
   \end{proof}
\section{Generalizations}\label{sec:5}
\subsection{Change of rings}
Throughout Section \ref{sec:4}, we work over an uncountable algebraically closed residue field. The algebraic closure hypothesis allows us to make more direct citations to the literature and the uncountability allows us to choose our hyperplane sections \textit{very} generally. This subsection contains the results that allow us to complete and extend the coefficient field. 

Our goal of this subsection is to prove Lemma \ref{lemma:gen-m-filt}, which states that for a linearly bounded $\mf$-filtration $\af_\bullet$ on a regular local $\Q$-algebra $(R, \mf_R)$ of dimension $n$, we have $\Ec_n(\af_\bullet) = \lct(\af_\bullet)$ if and only if $\widetilde{\af}_\bullet$ is the filtration corresponding to a monomial valuation.

We do this by constructing a local ring $(A, \mf_A)$ satisfying the hypotheses of Section \ref{sec:4} such that $\widehat{A}$ can be obtained from $\widehat{R}$ by a completed field extension. It suffices to suppose that $\af_\bullet$ comes from a valuation $v\in \mathrm{Val}_{R,\mf}.$ The invariants $\Ec_n, \lct$ are invariant under ascent $R\to \widehat{A}$ and descent $\widehat{A}\leftarrow A$, so the descended filtration $\af'_\bullet$ on $A$ satisfies $\Ec_n = \lct$. By Corollary \ref{cor:MAIN-filtration}, $\widetilde{\af'}_\bullet$ is the filtration associated to a monomial valuation on $A$. We then ascend this property along $A\to \widehat{A}$ using Lemma \ref{lemma:monomial-descent}, then descend it along $\widehat{A}\leftarrow R$ using Lemmas \ref{lemma:monomial-descent} and \ref{lemma:extn-sat}.
\begin{lemma}\label{lemma:monomial-descent}
	Let $\varphi: (R, \mf)\to (S, \nf)$ be a faithfully flat and regular extension of excellent regular local $\Q$-algebras such that $\mf S = \nf$. Let $\af_\bullet$ be a filtration on $R$ and $\bfr_\bullet:= \af_\bullet S$. Then $\bfr_\bullet$ is the filtration associated to a monomial valuation on $S$ if and only if $\af_\bullet$ is the filtration associated to a monomial valuation on $R$.
\end{lemma}
\begin{proof}	
	Suppose first that $\af_\bullet$ is the filtration associated to a monomial valuation $v = \val_{(y_1,\dots, y_r), (a_1,\dots, a_r)}$ on $R$. Then $y_1,\dots, y_r$ is part of a regular system of parameters for $S$ and for all $\lambda > 0$, we have
	\[
	\bfr_\lambda = \{y_1^{b_1}\dots y_r^{b_r}: \lr{\ab, \bb} \geq \lambda\}S,
	\]
	which means $\bfr_\bullet$ is the filtration associated to the monomial valuation $\val_{(\varphi(y_1),\dots, \varphi(y_r)),(a_1,\dots, a_r)}\in \mathrm{QM}(S, \mathrm{div}(\varphi(y_1\dots y_r)))$.

	Conversely, suppose $\bfr_\bullet$ is the filtration associated to a monomial valuation $w$ on $S$. As $\varphi$ is faithfully flat, for any $f\in R$, we have $f\in \af_\lambda$ if and only if $\varphi(f)\in \bfr_\lambda$. Consequently, $\af_\bullet = \af_\bullet(w|_R)$ is the filtration associated to the valuation $w|_R$. It remains to show that $w|_R$ is a monomial valuation. To see this, we will show that there exists a system of coordinates $\xb = x_1,\dots, x_n$ for $R$ and weights $\ab = a_1,\dots, a_n\in \R^n_{\geq 0}$ such that $w = \val_{\varphi(\xb), \ab} \in \mathrm{QM}(S, \mathrm{div}(\varphi(x_1\dots x_n)))$. Once this is shown, the equation \eqref{eqn:completion-expression} implies that $w|_R$ is the valuation associated to $\xb$ and $\ab$ in $\mathrm{QM}(R, \mathrm{div}(x_1\dots x_n))$.
	
	The descending filtration $\af_\bullet$ on $R$ naturally gives rise to a descending filtration on the cotangent space $\mf/\mf^2$, which we will use to recover the monomial coordinates for $w|_R$. For $\lambda>0$, we define $F_\lambda:= \frac{\af_\lambda + \mf^2}{\mf^2}$. Choose an $R/\mf$-basis $\bar{x}_1,\dots, \bar{x}_n$ for $\mf/\mf^2$ compatible with $F_\bullet$ in the sense that for all $\lambda > 0$, there exists an index $0\leq i_\lambda \leq n$ such that $F_\lambda = \mathrm{span}(\bar{x}_1,\dots, \bar{x}_{i_\lambda})$.
	
	As $\mf S = \nf$, the basis $\varphi(\bar{x}_1),\dots, \varphi(\bar{x}_n)$ is an $S/\nf$-basis for $\nf/\nf^2$ compatible with $F_\bullet \otimes_R S = \frac{\bfr_\bullet+\nf^2}{\nf^2}$. By Example \ref{ex:monomial-extn}, there exists a minimal generating set $\yb = y_1,\dots, y_n$ for $\nf$ and nonnegative real numbers $\ab = a_1\geq \dots\geq a_n$ such that $w = \val_{\yb, \ab}$. The indices $i_\bullet$ can be computed from the weights of $w$:
	\vspace{-1em} 
	\begin{adjustwidth}{1.5em}{0pt}
	\begin{claim}\label{claim:reusable_numerics}
		For all $\lambda>0$ we have $i_\lambda = \#\{1\leq i\leq n: a_i \geq \lambda\}$.
	\end{claim} 
	\begin{proof}[Proof of claim]
	For all $\lambda>0,$ we have $\frac{\bfr_\lambda+\nf^2}{\nf^2} = \mathrm{span}(\{\bar{y}_j: a_j\geq \lambda\})$. Comparing dimensions gives the result. 
	\end{proof}
	\end{adjustwidth}
	For $1\leq i\leq n$, choose $x_i\in \af_{a_i}$ lifting $\bar{x}_i$ mod $\mf^2$ and define $v:= \val_{\varphi(\xb), \ab}$. By Claim \ref{claim:reusable_numerics}, for each $1\leq i\leq n$, we have 
	\[a_i = \max\{\lambda\geq0: \varphi(x_i)\in \bfr_\lambda\} = w(\varphi(x_i)),\]
	so $v = r_{(S, \mathrm{div}(\varphi(x_1\dots x_n))}(w)$. As $A_S(v) = a_1+\dots+a_n = A_S(w)$, it follows from Theorem \ref{thm:disc-prop} (v) that $v = w$, proving the lemma.
		\end{proof}

The shortcoming of Lemma \ref{lemma:monomial-descent} is that it only allows us to ascend/descend the property of being a monomial filtration on the nose, rather than simply having a monomial saturation. To account for this, we show that a valuation filtration ascends to a saturated filtration.
		\begin{lemma}\label{lemma:extn-sat}
			Let $\varphi: (R,\mf)\to (S, \nf)$ be a faithfully flat regular extension of excellent regular local $\Q$-algebras such that $\mf S = \nf$. If $v\in \mathrm{Val}_{R,\mf}$ with $A_R(v) < \infty$, then the filtration $\bfr_\bullet$ given by $\bfr_\lambda = \af_\lambda(v)S$ is saturated.
		\end{lemma}
		\begin{proof}
			For the first step, we study the associated graded rings of the filtrations $\af_\bullet, \bfr_\bullet$. We have
			\[
			\gr_{\af_\bullet}(R) \otimes_R S = \left(\bigoplus_{\lambda \geq 0} \frac{\af_\lambda(v)}{\af_{>\lambda(v)}}\right)\otimes_R S \cong \bigoplus_{\lambda \geq 0} \frac{\bfr_\lambda}{\bfr_{>\lambda}} = \gr_{\bfr_\bullet}(S).
			\]
			The fact that $v$ is a valuation means that $\gr_{\af_\bullet}R$ is an integral domain. As $\varphi$ is geometrically regular, it follows that $\gr_{\bfr_\bullet}S$ is reduced. If we define $\mathrm{ord}_{\bfr_\bullet}: S\to \R_{\geq 0}$ by $\mathrm{ord}_{\bfr_\bullet}(f) = \max\{\lambda\geq 0: f\in \bfr_\lambda\}$ (which is a maximum and not a supremum by the fact that $\bfr_\lambda = \bfr_{\lambda-\varepsilon}$ for some $\varepsilon$), reducedness of $\gr_{\bfr_\bullet}(S)$ implies that $\ord_{\bfr_\bullet}(f^r) = r\ord_{\bfr_\bullet}(f)$ for all $f\in S, r \in \Z^+$.

			Suppose that $f\in \widetilde{\bfr}_\lambda$. Then for each $r\in \Z^+$, we have $f^r\in \widetilde{\bfr}_{r\lambda}\subseteq \Jc(\widetilde{\bfr}_\bullet^{r\lambda})$. By \cite[Proposition 2.12 and Corollary 2.16]{jonsson_valuations_2012} together with the fact that divisorial valuations agree on $\bfr_\bullet, \widetilde{\bfr}_\bullet$, we have $f^r\in \Jc(\bfr_\bullet^{r\lambda - \varepsilon})$ for all $\varepsilon>0$. Consequently, we have
			\[
			f^r\in \Jc( \bfr_\bullet^{r\lambda-\varepsilon}) \underbrace{=}_{\text{Lemma \ref{lemma:extension-basic}}} \Jc(\af_\bullet^{r\lambda-\varepsilon})S \underbrace{\subseteq}_{\text{\cite[Remark 6.3]{jonsson_valuations_2012}}} \af_{r\lambda - A_R(v)-\varepsilon}S = \bfr_{r\lambda - A_R(v)-\varepsilon}.
			\]
            Taking $\varepsilon\searrow 0$, left continuity of $\bfr_\bullet$ implies that  $f^r\in \bfr_{r\lambda - A_R(v)}$. Consequently, 
			\[\ord_{\bfr_\bullet}(f) = \lim_{r\to\infty} \frac{1}{r}\ord_{\bfr_\bullet}(f^r)\geq \lim_{r\to\infty} \frac{r\lambda - A_R(v)}{r} = \lambda,
			\]
			so $f\in \bfr_\lambda$. We conclude that $\bfr_\bullet = \widetilde{\bfr}_\bullet$, proving the claim. 
			\end{proof}
			We may now prove an analogue of Corollary \ref{cor:MAIN-filtration} without the restriction that $(R, \mf)$ is the local ring of an algebraic variety. 
			\begin{lemma}\label{lemma:gen-m-filt}
				Let $(R, \mf_R)$ be an excellent regular local $\Q$-algebra of dimension $n$. Let $\af_\bullet$ be a linearly bounded $\mf_R$-filtration. Then $\Ec_n(\af_\bullet) = \lct(\af_\bullet)$ if and only if there exists a monomial valuation $v\in \mathrm{Val}_{R,\mf_R}$ such that $\widetilde{\af}_\bullet = \af_\bullet(v)$.
			\end{lemma}
			\begin{proof}
                The implication $\Longleftarrow$ is Example \ref{example:monomial-is-sharp}. We argue the implication $\Longrightarrow$.
            
				Let $w\in \mathrm{Val}_{R,\mf}$ be a valuation computing $\lct(\af_\bullet)$: that is, we have $w(\af_\bullet) = 1$ and $\lct(\af_\bullet) = \lct(\af_\bullet(w)) = A_R(w)$. Then $\Ec_n(\af_\bullet)\leq \Ec_n(\af_\bullet(w)) \leq \lct(\af_\bullet(w)) = \lct(\af_\bullet)$, so the equality $\Ec_n = \lct$ holds for $\af_\bullet(w)$ as well. Moreover, the equality $\Ec_n(\af_\bullet) = \Ec_n(\af_\bullet(w))$ implies that $\widetilde{\af}_\bullet = \af_\bullet(w)$, so it suffices to prove that $w$ is a monomial valuation.
			
				The idea is to construct a roof $R \rightarrow S \leftarrow A$ where the maps $\rightarrow, \leftarrow$ satisfy the hypotheses of this section and $A$ is a local ring of an algebraic variety over an uncountable algebraically closed field. Let $k:= R/\mf_R$ and let $k\hookrightarrow k'$ be an uncountable algebraically closed extension. We set $\varphi: R\to S= \widehat{R}\widehat{\otimes}_k k'$ the natural extension map, which is faithfully flat, regular, and has $\mf_R S=: \mf_S$ the maximal ideal of $S$.
				
				Let $A = k'[x_1,\dots, x_n]_{(x_1,\dots, x_n)}, \mf_A = (x_1,\dots, x_n)A$. As $\widehat{A} \cong S$, every $\mf_S$-primary ideal in $S$ is extended from an $\mf_A$-primary ideal on $A$, so there exists an $\mf_A$-filtration $\af'_\bullet$ on $A$ with $\af'_\bullet S = \af_\bullet(w) S$. Lemma \ref{lemma:extension-basic} back and forth implies that $\Ec_n(\af'_\bullet) = \Ec_n(\af_\bullet) = \lct(\af_\bullet) = \lct(\af'_\bullet)$. By Corollary \ref{cor:MAIN-filtration}, there exists a monomial valuation $v\in \mathrm{Val}_{A, \mf_A}$ such that $\widetilde{\af'}_\bullet = \af_\bullet(v)$. As $\af_\bullet(w)S$ is saturated by Lemma \ref{lemma:extn-sat} and saturation commutes with completion, we have $\widetilde{\af'}_\bullet S = \af_\bullet(w) S$. Consequently,
				\[
				\af_\bullet(v)S = \widetilde{\af'}_\bullet S = \af_\bullet(w)S.
				\]
				Lemma \ref{lemma:monomial-descent} on the roof $R \rightarrow S\leftarrow A$ implies that $w$ is a monomial valuation.
			\end{proof}
\subsection{Centers of lower codimension}
In this subsection, we give the  most general version of the main theorem (Theorem \ref{thm:gen-main}). The strategy to go from Lemma \ref{lemma:gen-m-filt} to Theorem \ref{thm:gen-main} is similar to the proof of \cite[Theorem B]{baily2026homogeneousidealsminimalsingularity} in the lower codimension case: we approximate $\af_\bullet(v)$ by a sequence of $\mf$-filtrations, show that each of these enlarged filtrations satisfies the equality $\Ec_n = \lct$ by Lemma \ref{lemma:numerics} and must have monomial saturation by Lemma \ref{lemma:gen-m-filt}, then prove that the saturations must converge to $\af_\bullet(v)$ mod $\mf^2$ using Lemma \ref{lemma:thru-quotient}. This allows us to construct a flag of subspaces of the cotangent space $\mf/\mf^2$. The flag of subspaces lets us ``guess'' a system of coordinates $y_1,\dots, y_n$, and we can then prove that $v\in \mathrm{QM}(R, \mathrm{div}(y_1\dots y_n))$.

First, we describe the enlarged filtrations.
\begin{defn}[cf. \cite{jonsson_valuations_2012}, \S7.4]
	Let $(R, \mf)$ be an excellent regular local $\Q$-algebra. Let $\af_\bullet, \af'_\bullet$ be filtrations on $R$. When $\lambda \geq 0$, we define
	\[
	(\af_\bullet \oplus \af'_\bullet)_\lambda = \sum_{\lambda=\mu+\nu}\af_\mu\af'_\nu = \sum_{\substack{\lambda = \mu+\nu\\\mu,\nu\geq 0}}\af_\mu\af'_\nu.
	\]
    For $\lambda < 0$, we set $(\af_\bullet\oplus \af'_\bullet)_\lambda = R$.
\end{defn}
Next, we record three elementary lemmas about these enlarged filtrations.
\begin{lemma}\label{lemma:divval-of-enlarged}
Let $(R, \mf)$ be an excellent regular local $\Q$-algebra, let $\af_\bullet$ be a filtration and $I$ an ideal. For every divisorial valuation $u$ with center $\mf$ and every $\alpha>0$, we have
    \begin{equation}\label{eq:value-min-sum}
    u(\af_\bullet\oplus I^{\alpha\bullet}) = \min(u(\af_\bullet), \alpha u(I)).
    \end{equation}
\end{lemma}
\begin{proof}
    Using the fact that $u(\af_\mu)\geq \mu u(\af_\bullet)$, we compute
    \begin{equation}\label{eq:lb}
\lim_{\lambda\to\infty}\frac{u((\af_\bullet\oplus I^{\alpha\bullet})_\lambda)}{\lambda} = \lim_{\lambda\to\infty}\min_{\substack{\lambda = \mu+\nu\\0\leq \mu,\nu}}\frac{u(\af_\mu)+ \ceil{\alpha\nu}u(I)}{\lambda} 
\geq \min_{\substack{\lambda = \mu+\nu\\0\leq \mu,\nu}}\frac{\mu u(\af_\bullet)+ \alpha\nu u(I)}{\lambda};
    \end{equation}
    the minimum of a linear function on $[0,1]$ must be attained at an endpoint, so the RHS of \eqref{eq:lb} equals the RHS of \eqref{eq:value-min-sum}. The reverse inequality follows from the containments $I^{\alpha\bullet}\subseteq \af_\bullet\oplus I^{\alpha\bullet}$ and $\af_\bullet\subseteq \af_{\bullet}\oplus I^{\alpha\bullet}$.
\end{proof}
\begin{lemma}\label{lemma:cofinal}
    Let $(R, \mf)$ be an excellent regular local $\Q$-algebra. Let $v$ be a valuation with $A:=A_R(v)<\infty$. Then for all ideals $J$ and all $\lambda,\alpha>0$ such that $\alpha\lambda\in \Z^+$, we have
\[
(\af_\bullet(v)\oplus J^{\alpha\bullet})_\lambda \subseteq \overline{(\af_{\lambda-A}(v) + J^{\alpha\lambda})}.
\]
\end{lemma}
\begin{proof}
    Set $\af_\bullet:=\af_\bullet(v)$. We put $m = \alpha\lambda$ and compute
    \[
    (\af_\bullet \oplus J^{\alpha\bullet})_\lambda = \sum_{i=0}^m \af_{i/\alpha}J^{m-i}.
    \]
    By Lemma \ref{lemma:excellent-blum} we have $\af_{i/\alpha}^m\subseteq \af_{m/\alpha -A_R(v)}^i$. We thus have
    \begin{equation}\label{eq:intclosure}
    (\af_{i/\alpha}J^{m-i})^m\subseteq \af_{m/\alpha - A_R(v)}^iJ^{(m-i)m}\subseteq (\af_{m/\alpha-A_R(v)} + J^m)^m,
    \end{equation}
    implying $\af_{i/\alpha}J^{m-i} \subseteq \overline{(\af_{m/\alpha-A_R(v)}+J^m)}$.
\end{proof}

\begin{lemma}\label{lemma:thru-quotient}
    Let $(R, \mf)$ be an excellent regular local $\Q$-algebra. Let $v$ be a valuation with $A_R(v)<\infty$. Then for each $\lambda>0, N\in \Z^+$ there exists $\alpha_0>0$ such that for all $\alpha\geq \alpha_0$ we have
    \[
    \af_\lambda(v)\subseteq \widetilde{(\af_\bullet(v)\oplus \mf^{\alpha\bullet})}_\lambda\subseteq \af_\lambda(v) + \mf^N.
    \]
\end{lemma}
\begin{proof}
      Set $\af_\bullet:= \af_\bullet(v)$. Fix $0<\varepsilon<\lambda$ such that $\af_\lambda = \af_{\lambda-\varepsilon}$. Choose $t\gg 0$ and positive integers $r,s$ such that
    \[
    \frac{\lambda - \varepsilon}{t-A_R(v)}<\frac{r}{s} <\frac{\lambda}{t}.
    \]
    Let $B$ denote the asymptotic multiplier ideal $\Jc(\af_\bullet^t)$. \cite[Proposition 6.2 and Remark 6.3]{jonsson_valuations_2012} imply that $v(B)\geq t - A_R(v)$ and for every valuation $u$ on $R$, we have $u(B)\leq tu(\af_\bullet)$. Choose $M\geq M_0$ such that Lemma \ref{lemma:rational-integral} holds for $I=B$ and set $\alpha_0:= M/t$. We then have, for all divisorial valuations $u$ and $f\in \widetilde{(\af_\bullet\oplus \mf^{\alpha\bullet})}_\lambda$, the bounds
    \begin{equation}\label{eq:ratl}
    u(f) \geq \lambda\min\{u(\af_\bullet), \alpha u(\mf)\} \geq \frac{\lambda}{t}\min \{u(B), Mu(\mf)\}\geq \frac{r}{s}\min\{u(B), Mu(\mf)\}.
    \end{equation}
    As \eqref{eq:ratl} holds for each of the Rees valuations of $(B + \mf^M)$, we have 
    \[
    (\widetilde{\af_\bullet \oplus \mf^{\alpha\bullet}})_\lambda\subseteq \overline{(B + \mf^M)^{r/s}}\subseteq \overline{B^{r/s}} + \mf^N,
    \]
    so the claim follows once we show that $\overline{B^{r/s}}\subseteq \af_\lambda$. To see this, 
    \[v(\overline{B^{r/s}})\geq \frac{r}{s}v(B)\geq \frac{r}{s}(t-A_R(v)) \geq \lambda - \varepsilon,\] hence $\overline{B^{r/s}}\subseteq \af_{\lambda-\varepsilon} = \af_\lambda$.
\end{proof}
Using Lemmas \ref{lemma:divval-of-enlarged}, \ref{lemma:cofinal}, and \ref{lemma:thru-quotient}, we estimate the quantities $\Ec_n, \lct$ of the enlarged filtration. The goal is to show that if $\Ec_l(\af_\bullet) = \lct(\af_\bullet)$, then the equality $\Ec_n(\af_\bullet) = \lct(\af_\bullet)$ holds.
\begin{lemma}\label{lemma:numerics}
    Let $(R, \mf)$ be an excellent regular local $\Q$-algebra. Let $J\subseteq R$ be an ideal with height $l$ and $\af_\bullet$ a $J$-linearly bounded filtration. Then there exists $\alpha_0\gg 0$ such that for all  $\alpha\geq \alpha_0$ we have:
    \begin{enumerate}
        \item $e_j(\af_\bullet \oplus \mf^{\alpha\bullet}) = e_j(\af_\bullet)$ for all $1\leq j\leq l$;
        \item $\Ec_n(\af_\bullet \oplus \mf^{\alpha\bullet})\geq \Ec_l(\af_\bullet) + \frac{n-l}{\alpha}$;
        \item $\lct(\af_\bullet \oplus \mf^{\alpha\bullet})  \leq \lct(\af_\bullet) + \frac{n-l}{\alpha}$. 
    \end{enumerate}
\end{lemma}
\begin{proof}
    First, by Lemma \ref{lemma:extension-basic} we may without loss of generality assume that $R$ contains an uncountable field. Choose $L = (h_{l+1},\dots, h_n)$ such that \(e_j((\af_\bullet \oplus \mf^{\alpha\bullet})_m) = e_j((\af_\bullet\oplus \mf^{\alpha\bullet})_m\cdot(R/L))\) for all $m,\alpha\in \Z^+$ and $1\leq j\leq l$ and the same equality holds for $\af_m$. Set $\bar{R} = R/L, \bar{\mf} = \mf\bar{R}$, and $\bfr_\bullet$ for the expansion of $\af_\bullet$ to $\bar{R}$.

    First, we note that $\sqrt{\af_1\cdot \bar{R}} = \bar{\mf}$, so there exists $C\geq 0$ such that $\bar{\mf}^{\ceil{m C}}\subseteq \bfr_m$ for all $m\in \Z^+$. Consequently, for $\alpha\geq C$ we have
    \[
    \bfr_m\subseteq \sum_{\mu+\nu = m}\bfr_\mu \bar{\mf}^{\ceil{\alpha \nu}} \subseteq \sum_{\mu+\nu=m}\bfr_\mu\bfr_{\floor{\nu}} \subseteq \bfr_{m-1};
    \]
    we conclude that $\bfr_\bullet\oplus \mf^{\alpha\bullet}$ and $\bfr_\bullet$ have the same asymptotic multiplicities, proving (1) for integer $\alpha\geq \alpha_0$. For non-integer $\alpha$, we simply have 
    \[
e_j(\af_\bullet) = e_j(\af_\bullet\oplus \mf^{\floor{\alpha}\bullet})\leq e_j(\af_\bullet\oplus \mf^{\alpha\bullet})\leq e_j(\af_\bullet\oplus \mf^{\ceil{\alpha}\bullet}) = e_j(\af_\bullet).
\]
    For (2) and (3), we now let $\alpha\in \R^+$ and choose $L$ depending on $\alpha$. We note that \cite[Corollary 3.2]{bivia_mixed_2016} implies that $\frac{e_{j-1}(\af_\bullet\oplus \mf^{\alpha\bullet})}{e_j(\af_\bullet\oplus \mf^{\alpha\bullet})}\geq \frac{1}{\alpha}$; applying this estimate for $j = l+1,\dots, n$ implies the desired bound. 
    
    For (3) we must show that $\widetilde{\af_\bullet\oplus L^{\alpha\bullet}} = \widetilde{\af_\bullet\oplus \mf^{\alpha\bullet}}$. As $L$ is a reduction of $\mf$ in $R/\af_1$,
    \begin{equation}\label{eq:containment}
    \frac{\mf^N + \af_1}{\af_1} = \frac{L\mf^{N-1} +\af_1}{\af_1}, \text{ which implies }\mf^N\subseteq \af_1+L\mf^{N-1}
    \end{equation}
    for some $N\in \Z^+$ depending on $\af_1$ but not $L$ \cite[Corollary 8.6.7]{huneke_integral}. We claim that $\alpha\geq N$ suffices.

    For a divisorial valuation $u$ on $R$ with center $\mf$, we have 
    \begin{equation}\label{eq:2ex}
   u(\af_\bullet\oplus L^{\alpha\bullet}) = \min(u(\af_\bullet), \alpha u(L)),\qquad u(\af_\bullet \oplus \mf^{\alpha\bullet}) = \min(u(\af_\bullet), \alpha u(\mf)).
    \end{equation}
    As $L\subseteq \mf$ we have $u(L)\geq u(\mf)$; if $u(L) = u(\mf)$ then the two expressions \eqref{eq:2ex} agree immediately. Otherwise, the containment \eqref{eq:containment} implies that 
    \[Nu(\mf) \geq \min(u(\af_1), u(L) + (N-1)u(\mf));\] the second term is strictly larger than $Nu(\mf)$ so we must have $Nu(\mf)\geq u(\af_1)$. It follows that
    \[
    u(\af_\bullet)\leq u(\af_1) \leq Nu(\mf) \leq \alpha u(\mf)\leq \alpha u(L),
    \]
    so both expressions \eqref{eq:2ex} equal $u(\af_\bullet)$. 
    Consequently, we have $\widetilde{\af_\bullet\oplus \mf^{\alpha\bullet}}=\widetilde{\af_\bullet\oplus L^{\alpha\bullet}}$, so we prove (3) for the filtration $\af_\bullet\oplus L^{\alpha\bullet}$. Choose a valuation $v$ computing $\lct(\af_\bullet)$ with $v(\af_\bullet)=1$. We then have
    \begin{align*}
    \lct(\af_\bullet\oplus L^{\alpha\bullet}) &  \underbrace{\leq}_{\text{monotonicity}}
    \lct(\af_\bullet(v)\oplus L^{\alpha\bullet}) = \lim_{\substack{\lambda\to\infty
    \\ \lambda\alpha\in \Z^+}} \lambda\lct((\af_\bullet(v) \oplus L^{\alpha\bullet})_\lambda) \\
    &\underbrace{\leq}_{\text{Lemma \ref{lemma:cofinal}}} \lim_{\substack{\lambda\to\infty\\ \lambda\alpha\in \Z^+}} \lambda\lct(\af_{\lambda - A_R(v)}(v) +L^{\alpha\lambda})\\
    &\underbrace{\leq}_{\text{Lemma \ref{lemma:exc-subadd}}} \lim_{\substack{\lambda\to\infty\\ \lambda\alpha\in \Z^+}} \lambda\lct(\af_{\lambda-A_R(v)}(v)) + \lambda \lct(L^{\alpha\lambda}) = \lct(\af_\bullet) + \frac{n-l}{\alpha}.\qedhere
    \end{align*}
\end{proof}
Finally, we prove the main theorem.
\begin{theorem}\label{thm:gen-main}
	Let $(R, \mf)$ be an excellent regular local $\Q$-algebra. Let $v\in \mathrm{Val}_R$ with $A_R(v) < \infty$. Suppose that $c_R(v) =: \pf$ has height $l$. Then the following are equivalent:
    \begin{enumerate}[(i)]
        \item $\Ec_l(\af_\bullet(v)) = A_R(v) < \infty$;
        \item $\Ec_l(\af_\bullet(v)) = \lct(\af_\bullet(v)) < \infty$;
        \item $v$ is a monomial valuation.
    \end{enumerate}
\end{theorem}
\begin{proof}
    The implications (i)$\implies$(ii) and (iii)$\implies$(i) are as in the proof of Theorem \ref{thm:MAIN} and Theorem \hyperref[thm:intro-val]{B}. We assume (ii) holds and deduce (iii). Let $n:=\dim R$. Set $\af_\bullet:= \af_\bullet(v)$. Lemma \ref{lemma:numerics} implies that
    \[\Ec_l(\af_\bullet) + \frac{n-l}{\alpha}\leq \Ec_n(\af_\bullet \oplus \mf^{\alpha\bullet}) \leq\lct(\af_\bullet \oplus \mf^{\alpha\bullet})\leq \lct(\af_\bullet) + \frac{n-l}{\alpha} = \Ec_l(\af_\bullet) + \frac{n-l}{\alpha}\] for all $\alpha\geq \alpha_0$. By Lemma \ref{lemma:gen-m-filt}, it follows that each $\widetilde{\af_\bullet \oplus \mf^{\alpha\bullet}}$ is the filtration associated to a monomial valuation $v_\alpha$. The valuation $v_\alpha$ is determined by some system of coordinates $y_1^{(\alpha)},\dots, y_n^{(\alpha)}$ and some weight vector $\ab^{(\alpha)}$ which a fortiori satisfies (up to reordering) 
    \begin{equation}\label{eq:closed-form-of-a_i}
    a^{(\alpha)}_i = \frac{e_{i-1}(\af_\bullet \oplus \mf^{\alpha\bullet})}{e_i(\af_\bullet \oplus \mf^{\alpha\bullet})}, 1\leq i\leq l\qquad a_i^{(\alpha)} = \frac{1}{\alpha}, l+1\leq i\leq n.\end{equation}
    As the $a_i^{(\alpha)}$ stabilize to $\frac{e_{j-1}(\af_\bullet)}{e_j(\af_\bullet)}$ for $1\leq j\leq l$, we define $a_j$ to be their stable value and for $l+1\leq j\leq n$ we set $a_j = 0$.
    
   As in Lemma \ref{lemma:monomial-descent}, we consider decreasing sequences of subspaces of $\mf/\mf^2$ described by 
    \[
    F^{(\alpha)}_\lambda:= \frac{\widetilde{\af_\bullet\oplus \mf^{\alpha\bullet}}_\lambda+\mf^2}{\mf^2}\qquad F_\lambda:=\frac{\af_\lambda+\mf^2}{\mf^2}.
    \]
    Applying Lemma \ref{lemma:thru-quotient} with $N = 2$ says that 
    \(\bigcap_{\alpha\geq \alpha_0}F^{(\alpha)}_\lambda = F_\lambda. 
    \)
    Choose a basis $\bar{y_1},\dots, \bar{y_n}$ for $\mf/\mf^2$ compatible with $F_\bullet$ and for each $1\leq i\leq n$ define $b_i:= \sup(\{0\}\cup \{\lambda>0: \bar{y}_i\in F_\lambda\})$ arranged so that $b_1\geq \dots \geq b_n$. We may read the values of the $b_i$ from \eqref{eq:closed-form-of-a_i}. The jumping numbers of the $F^{(\alpha)}_\lambda$ correspond to the weights of the coordinates $y_i^{(\alpha)}$: the first $l$ stable weights give $b_i = a_i$ for $1\leq i\leq l$ and the vanishing weights of the $y_i^{(\alpha)}$ for $l+1\leq i\leq n$ give $b_{l+1}=\dots = b_n = 0$.
    
    Choose $y_i\in \af_{a_i}$ lifting $\bar{y}_i$ mod $\mf^2$ for $1\leq i\leq l$ and for $l+1\leq i\leq n$ choose $y_i\in \mf$ lifting $\bar{y}_i$. Let $w$ denote the monomial valuation determined by coordinates $y_i$ and the weights $a_i$: as $w(y_i) = a_i = b_i = v(y_i)$, we have $w=r_{(R, \mathrm{div}(y_1\dots y_n))}(v)$. Then we have $w\leq v$ by \cite[Corollary 4.8]{jonsson_valuations_2012}, but $A_R(w) = a_1+\dots + a_n$ by Theorem \ref{thm:disc-prop} (iii), which coincides with $\Ec_l(\af_\bullet(v))$ by \eqref{eq:closed-form-of-a_i}.

    Next, we pick a valuation $w'$ computing $\lct(\af_\bullet(v))$, normalized so that $w'(\af_\bullet(v)) = 1$. Then $v\leq w'$ and $A_R(w') = \Ec_l(\af_\bullet(v))$. We compute
    \[
    A_R(w) \leq A_R(r_{(R, \mathrm{div}(y_1\dots y_n))}(w'))\leq A_R(w') = A_R(w).
    \]
    The first inequality is because log discrepancy is monotone on a given log-smooth model and 
    \[w = r_{(R, \mathrm{div}(y_1\dots y_n))}(v)\leq r_{(R, \mathrm{div}(y_1\dots y_n))}(w').\] As each inequality is forced to be sharp, we conclude that indeed $w = r_{(R, \mathrm{div}(y_1\dots y_n))}(w')$. From there, we conclude from Theorem \ref{thm:disc-prop} that $w = w'$. The valuation $v$ sits in between, so we conclude $v = w$ is monomial.
\end{proof}
\printbibliography

\end{document}